\documentclass[12pt,a4paper,reqno]{amsart}
\usepackage[T1]{fontenc}
\usepackage{lmodern,amsmath,amssymb,mathtools,esint,microtype,cite}
\usepackage[a4paper,top=23mm,bottom=23mm,left=25mm,right=25mm]{geometry}
\usepackage[dvipsnames]{xcolor}
\usepackage[colorlinks,allcolors=Fuchsia]{hyperref}
\numberwithin{equation}{section}
\newtheorem{theorem}[equation]{Theorem}
\newtheorem{proposition}[equation]{Proposition}
\newtheorem{lemma}[equation]{Lemma}
\newtheorem{corollary}[equation]{Corollary}
\theoremstyle{definition}
\newtheorem{definition}[equation]{Definition}
\theoremstyle{remark}

\DeclareMathOperator*{\esssup}{ess\,sup}
\DeclareMathOperator*{\essinf}{ess\,inf}
\DeclareMathOperator*{\osc}{osc}

\newcommand{\loc}{\mathrm{loc}}
\renewcommand{\le}{\leqslant}
\renewcommand{\ge}{\geqslant}
\allowdisplaybreaks[1]
\title[]{$C^{1,\alpha}$ regularity for orthotropic equations with different exponents}

\author{Mikyoung Lee}
  \address{Mikyoung Lee, Department of Mathematics and Institute of Mathematical Science, Pusan National University, Busan
46241, Republic of Korea}
\email{mikyounglee@pusan.ac.kr}

\author{Jihoon Ok}
\address{Jihoon Ok, Department of Mathematics, Institute for Mathematical and Data Science, Sogang University, Seoul 04107, Republic of Korea}
\email{jihoonok@sogang.ac.kr}

\author{Bianca Stroffolini}
\address{Bianca Stroffolini, Department of Mathematics and Applications “R. Caccioppoli”, University of
Naples Federico II, Via Cintia, Monte S. Angelo, 80126 Naples, Italy}
\email{bstroffo@unina.it}
\date{\today}
\subjclass[2020]{35J70, 35B65}
\keywords{Orthotropic equations; $C^{1,\alpha}$ regularity; nonuniform ellipticity;  intrinsic scaling}

\makeatletter
\@namedef{subjclassname@2020}{\textup{2020} Mathematics Subject Classification}
\makeatother

\begin{document}
\begin{abstract}
We study the regularity of the gradient of local weak solutions to the orthotropic equation $\sum_{i=1}^n(|u_{x_i}|^{p_i-2}u_{x_i})_{x_i}=0$ with $2\le p_1\le\cdots\le p_n<\infty$. 
This equation is nonuniformly elliptic when $p_n>2$, and it degenerates separately in each coordinate direction.
We prove that every locally Lipschitz local weak solution is of class $C^{1,\alpha}_{\loc}$ for some $\alpha$ depending only on $n$ and $p_n$.
Combined with known Lipschitz regularity results, this applies to every local weak solution when all the exponents coincide, and to every locally bounded local weak solution in the general case. 
\end{abstract}
\maketitle

\section{Introduction}\label{sec:intro}

In this paper, we study the interior regularity of the gradient of local weak solutions to the orthotropic equation
\begin{equation}\label{eq:model}
 \sum_{i=1}^n\big(|u_{x_i}|^{p_i-2}u_{x_i}\big)_{x_i}=0\qquad\text{in }\Omega,
\end{equation}
where $\Omega$ is an open set in $\mathbb R^n$ with $n\ge2$ and $2\le p_i<\infty$ for $i=1,\ldots,n$. 
We assume without loss of generality that
\begin{equation}\label{eq:order}
 2\le p_1\le p_2\le\cdots\le p_n<\infty .
\end{equation}
Equation \eqref{eq:model} is the Euler--Lagrange equation of the orthotropic functional
\[
 \mathfrak F(u;B):=\sum_{i=1}^n\frac1{p_i}\int_B|u_{x_i}|^{p_i}\,dx ,\qquad B\Subset\Omega .
\]
We write $\mathbf p:=(p_1,\ldots,p_n)$ and
\[
 W^{1,\mathbf p}_{\loc}(\Omega):=\big\{u\in W^{1,1}_{\loc}(\Omega):\ u_{x_i}\in L^{p_i}_{\loc}(\Omega),\ i=1,\ldots,n\big\}.
\]
We first recall the notions of solution considered throughout the paper.

\begin{definition}
A function $u\in W^{1,\mathbf p}_{\loc}(\Omega)$ is called a local weak solution of \eqref{eq:model} if
\[
 \sum_{i=1}^n\int_\Omega|u_{x_i}|^{p_i-2}u_{x_i}\zeta_{x_i}\,dx=0
 \qquad\text{for every }\ \zeta\in C^\infty_0(\Omega).
\]
A function $u\in W^{1,\mathbf p}_{\loc}(\Omega)$ is called a local minimizer of $\mathfrak F$ if, for every ball $B\Subset\Omega$,
\[
 \mathfrak F(u;B)\le\mathfrak F(u+\zeta;B)\qquad\text{for every }\ \zeta\in C^\infty_0(B).
\]
\end{definition}
Since $\mathfrak F$ is convex, a function $u\in W^{1,\mathbf p}_{\loc}(\Omega)$ is a local
minimizer of $\mathfrak F$ if and only if it is a local weak solution of \eqref{eq:model}.

In this paper, we prove that the gradient of every locally Lipschitz local weak solution of \eqref{eq:model} is locally H\"older continuous in every dimension. 
Our main result is the following.

\begin{theorem}\label{thm:main}
Assume \eqref{eq:order}, and let $u\in W^{1,\infty}_{\loc}(\Omega)$ be a local weak solution of
\eqref{eq:model}. Then $u\in C^{1,\alpha}_{\loc}(\Omega)$ for some $\alpha=\alpha(n,p_n)\in(0,1)$.
Moreover, for any ball $B_{2R}=B_{2R}(x_0)\Subset\Omega$, we have the estimate
\begin{equation}\label{eq:main}
 |\nabla u(x)-\nabla u(y)|\le c\,M^{\gamma}\left(\frac{|x-y|}{R}\right)^{\alpha}
 \qquad\text{for all }\ x,y\in B_R,
\end{equation}
where
\[
 M:=\max\{1,\|\nabla u\|_{L^\infty(B_{2R})}\},\qquad
 \gamma:=1+(1+\alpha)\Big(1-\frac{p_1}{p_n}\Big)\in[1,2),
\]
and $c=c(n)>0$.
\end{theorem}

Combining Theorem~\ref{thm:main} with the Lipschitz regularity results in \cite{BBLV} and
\cite{BBLipschitz}, we obtain the following two corollaries.

\begin{corollary}\label{cor:equal}
Let $p_1=\cdots=p_n=p\ge2$, and let $u\in W^{1,p}_{\loc}(\Omega)$ be a local weak solution of \eqref{eq:model}. 
Then $u\in C^{1,\alpha}_{\loc}(\Omega)$ with $\alpha=\alpha(n,p)\in(0,1)$ given in Theorem~\ref{thm:main}. 
Moreover, for any ball $B_{4R}=B_{4R}(x_0)\Subset\Omega$, we have that for every $x,y\in B_R$,
\[
 |\nabla u(x)-\nabla u(y)|\le c\,\|\nabla u\|_{L^\infty(B_{2R})}\left(\frac{|x-y|}{R}\right)^{\alpha} \le c\left(\frac{|x-y|}{R}\right)^{\alpha} \left(\fint_{B_{4R}} |\nabla u|^p\,dx\right)^{1/p},
\]
where $c=c(n,p)>0$.
\end{corollary}

\begin{corollary}\label{cor:bounded}
Assume \eqref{eq:order}, and let $u\in W^{1,\mathbf p}_{\loc}(\Omega)\cap L^\infty_{\loc}(\Omega)$ be a local weak solution of \eqref{eq:model}. 
Then $u\in C^{1,\alpha}_{\loc}(\Omega)$ with $\alpha=\alpha(n,p_n)\in(0,1)$ given in Theorem~\ref{thm:main}, and the estimate \eqref{eq:main} holds for any ball $B_{2R}\Subset\Omega$.
\end{corollary}

Indeed, under the assumptions of Corollary~\ref{cor:equal} and Corollary~\ref{cor:bounded}, $u$
is locally Lipschitz in $\Omega$ by \cite[Theorem~1.1]{BBLV} and \cite[Theorem~1.1]{BBLipschitz}, respectively, and hence Theorem~\ref{thm:main} applies. 
Here we recall that these Lipschitz regularity results are stated for local minimizers of $\mathfrak F$, which coincide with local weak solutions of \eqref{eq:model}. 
Moreover, if $p_1=\cdots=p_n$, then \eqref{eq:model} is invariant under the multiplication of $u$ by positive constants. 
Hence, the estimate in Corollary~\ref{cor:equal} follows by applying \eqref{eq:main} to $u/\|\nabla u\|_{L^\infty(B_{2R})}$, for which $M=1$, provided that $\|\nabla u\|_{L^\infty(B_{2R})}>0$.

We also point out that, when $p_n>2$, the exponent $\alpha$ in Theorem~\ref{thm:main} cannot be larger than $1/(p_n-1)$. Indeed, the function
\[
u(x)=\frac{p_n-1}{p_n}|x_n|^{\frac{p_n}{p_n-1}}-\frac{p_1-1}{p_1}|x_1|^{\frac{p_1}{p_1-1}},
\qquad x\in\mathbb R^n,
\]
is a local weak solution of \eqref{eq:model} in $\mathbb R^n$, since $|u_{x_n}|^{p_n-2}u_{x_n}=x_n$, $|u_{x_1}|^{p_1-2}u_{x_1}=-x_1$ and $u_{x_i}=0$ for $1<i<n$,
while $u_{x_n}$ is H\"older continuous only with exponent $1/(p_n-1)$ near the hyperplane $\{x_n=0\}$; see also \cite[Remark~1.1]{BB}.

When $p_n>2$, equation \eqref{eq:model} is a basic example of a \textit{nonuniformly elliptic} equation. 
Following \cite{BM20,DFM21}, for a convex integrand $F\in C^2(\mathbb R^n)$, the ellipticity of the functional $\int F(Du)\,dx$ is measured by the ellipticity ratio
\[
 \mathcal R_F(\xi):=\frac{\text{highest eigenvalue of }D^2F(\xi)}
 {\text{lowest eigenvalue of }D^2F(\xi)},\qquad \xi\in\mathbb R^n,
\]
and this functional is called nonuniformly elliptic if $\limsup_{|\xi|\to\infty}\mathcal R_F(\xi)=\infty$; see the surveys \cite{Min06,MR21}. 
For instance, $\mathcal R_F(\xi)=p-1$ for $F(\xi)=|\xi|^p/p$ with $p>2$, and so the $p$-Laplace equation is degenerate at $\xi=0$, but uniformly elliptic. 
On the other hand, the integrand $G(\xi):=\sum_{i=1}^n|\xi_i|^{p_i}/p_i$ of $\mathfrak F$ satisfies
\[
 \mathcal R_G(\xi)=\frac{\max_i(p_i-1)|\xi_i|^{p_i-2}}{\min_i(p_i-1)|\xi_i|^{p_i-2}} .
\]
Hence, if $p_n>2$, then \eqref{eq:model} is nonuniformly elliptic even when $p_1=\cdots=p_n$, and it degenerates on the union of the coordinate hyperplanes $\{\xi_i=0\}$ with $p_i>2$, which
is an unbounded set. 
When $p_1<p_n$, the functional $\mathfrak F$ is also a model example of functionals with $(p,q)$-growth in the sense of Marcellini \cite{Mar89,Mar91}, with $p=p_1$ and $q=p_n$.
The regularity theory for such functionals has been developed extensively; we refer, for instance, to \cite{ELM04} for sharp results under bounds on the gap $q/p$, to \cite{BM20,DFM21} for Lipschitz bounds, and to \cite{CM15a,DFM23a,DFM25a} for the H\"older continuity of the gradient. 
In the standard $(p,q)$-growth models considered there, the ellipticity ratio grows at most polynomially, and so a local Lipschitz bound makes the problem uniformly elliptic on the range of the gradient. 
This is not the case for \eqref{eq:model} when $p_n>2$: even for a Lipschitz solution $u$, the ratio $\mathcal R_G(\nabla u)$ is infinite on the set where $\nabla u\ne0$ and $u_{x_i}=0$ for some $i$ with $p_i>2$.
Therefore, the regularity theory for \eqref{eq:model} relies on its orthotropic structure.

The study of the regularity of minimizers of orthotropic functionals goes back to the work of Ural'tseva and Urdaletova~\cite{UU}. 
When $p_1=\cdots=p_n=p\ge2$, Bousquet, Brasco, Leone and Verde~\cite{BBLV} proved that local weak solutions of \eqref{eq:model} are locally Lipschitz in every dimension, by means of Caccioppoli-type inequalities involving different partial derivatives of the solution. 
This approach was extended by the present authors in \cite{LOS} to orthotropic functionals with general growth.
For different exponents satisfying \eqref{eq:order}, Bousquet and Brasco~\cite{BBLipschitz} proved that locally bounded local minimizers of $\mathfrak F$ are locally Lipschitz, with no restriction on the ratio $p_n/p_1$; see \cite{BBL} for the case $1<p_1\le\cdots\le p_n\le2$.

The continuity of the gradient is a more delicate issue, and most of the known results are restricted to the plane. 
Bousquet and Brasco~\cite{BB} proved that local weak solutions of \eqref{eq:model} with $n=2$ and $p_1=p_2=p$ are $C^1$ for every $1<p<\infty$. 
For $n=2$ and $2\le p_1<p_2$, Lindqvist and Ricciotti~\cite[Theorem~1.2]{LR} obtained a logarithmic modulus of continuity for the gradient, and Bousquet~\cite[Theorem~1.1]{Bplane} proved the $C^1$ regularity of Lipschitz local minimizers for all $1<p_1\le p_2<\infty$. 
Very recently, in the case $n=2$ and $p_1=p_2=p$, Katgi~\cite{Katgi} obtained the sharp H\"older exponent $1/(p-1)$ of the gradient for $p>2$, and Miao and Xiao~\cite{MX} proved the $C^{1,\alpha}$ regularity for every $1<p<\infty$. 
In higher dimensions, the continuity of the gradient of Lipschitz minimizers of orthotropic functionals was explicitly raised as an open problem in \cite[Remark~1.3~(2)]{BBLV}, \cite[Section~7, Problem~3]{Mooney} and \cite[Remark~1.2]{BBL}.
Theorem~\ref{thm:main} addresses this problem when $p_i\ge2$ for all $i$.

Let us briefly describe the main idea of the proof. Since \eqref{eq:model} can degenerate separately in different coordinate directions, a lower bound for $|u_{x_1}|$ provides ellipticity only
in the $x_1$-direction. In order to obtain information in the other directions, we fix a ball
$B\Subset\Omega$, and set $\sigma:= \esssup_B\sum_{i=1}^n|u_{x_i}|$ and
\[
 w:=\sigma-u_{x_1} \ge\ |u_{x_2}|
 \qquad\text{a.e. in }\ B
\]
(see \eqref{w:def} for the general form, and Step~2 in the proof of Proposition~\ref{prop:osc} for the choice of $\sigma$ and the direction).
Then, for $0<\delta<1$, we have $\sigma-\partial_{e_1+\delta e_2}u=w-\delta u_{x_2}$, which lies
between $(1-\delta)w$ and $(1+\delta)w$, where $\partial_\ell u$ denotes the derivative of $u$ in
the direction $\ell\in\mathbb R^n$. Moreover, if $u$ is smooth,
then at points where $u_{x_1}\ne0$,
\[
 w_{x_2}=-\frac{\partial_{e_1+\delta e_2}\big[|u_{x_1}|^{p_1-2}u_{x_1}\big]
 -\partial_{e_1}\big[|u_{x_1}|^{p_1-2}u_{x_1}\big]}{\delta(p_1-1)|u_{x_1}|^{p_1-2}}
\]
(cf. \eqref{eq:reconstruct}). The two terms in the numerator can be estimated by Caccioppoli
inequalities for difference quotients on the level sets of $\sigma-\partial_{e_1+\delta e_2}u$
and of $w$ (Lemma~\ref{lem:dq}), which are comparable to each other, while only the coefficient
in the $x_1$-direction appears in the denominator. In this way, we obtain energy estimates for
$w$ in every direction from the nondegeneracy in the $x_1$-direction
(Proposition~\ref{prop:energy}). Here, the assumption $p_i\ge2$ ensures that the derivative of
$t\mapsto|t|^{p_i-2}t$ is bounded on bounded intervals (see \eqref{eq:Aiupper}), which is used
in the proof of Lemma~\ref{lem:dq}.

The second ingredient is an intrinsic scaling adapted to the orthotropic structure. 
Since the exponents $p_i$ may be different, a single scaling cannot normalize all the partial derivatives at once. 
For a point $z$ and a level $\omega>0$, we therefore choose a scaling factor $t_i(\omega)$ in the $x_i$-direction according to the size of $|u_{x_i}(z)|$ (see \eqref{eq:intr-width}), and rescale $u$ on the ellipsoid $\mathcal E(s,\omega)$ with semiaxes $s/t_1(\omega),\ldots,s/t_n(\omega)$ (see \eqref{eq:ellipsoid}). 
The rescaled function is a weak solution of a normalized equation, in which the $x_i$-direction may be degenerate if $|u_{x_i}(z)|$ is small compared with $t_i(\omega)$, and nondegenerate otherwise (see \eqref{eq:Ai}). 
Since the reduction of the oscillation in Proposition~\ref{prop:osc} holds uniformly for this class of equations, it can be iterated on a sequence of shrinking ellipsoids (Lemma~\ref{lem:intrinsic}).

The paper is organized as follows. 
In Section~\ref{sec:prelim}, we introduce the notation and a class of normalized equations. 
In Section~\ref{sec:normalized-est}, we prove Caccioppoli-type inequalities for directional derivatives, apply De Giorgi's method, and obtain a reduction of the oscillation of every partial derivative for these equations. 
Finally, in Section~\ref{sec:proof}, we prove Theorem~\ref{thm:main} by iterating this reduction with an intrinsic scaling on ellipsoids.

%%%%%%%%%%%%%%%%%%%%%%%%%%%%%%%%%%%%%%%%%%%%%%%%%%%%%%%%%%%%%%%%%%%%%%%%%%%%%%%%%%%%%%%%%%%%%%%%%%%%%%%%%%%%%%%%%%%%%%%%%%%%%%%%%%%%%%%%%%%%%%%%%%%%%%%%%%%%%%%%%%%%%%
%%%%%%%%%%%%%%%%%%%%%%%%%%%%%%%%%%%%%%%%%%%%%%%%%%%%%%%%%%%%%%%%%%%%%%%%%%%%%%%%%%%%%%%%%%%%%%%%%%%%%%%%%%%%%%%%%%%%%%%%%%%%%%%%%%%%%%%%%%%%%%%%%%%%%%%%%%%%%%%%%%%%%%

\section{Preliminaries and notation}\label{sec:prelim}

\subsection{Notation}
We denote by $B_r(x_0)$ the open ball in $\mathbb R^n$ with center $x_0$ and radius $r>0$, and we write $B_r=B_r(x_0)$ when the center is fixed. We denote by $e_1,\ldots,e_n$ the standard basis of $\mathbb R^n$. For a function $f$, we write $f_{x_i}$ for its partial derivative with respect to $x_i$, and, for a vector $\ell=(\ell_1,\ldots,\ell_n)\in\mathbb R^n$, which need not be a unit vector,
\[
 \partial_\ell f:=\sum_{i=1}^n\ell_if_{x_i}=\nabla f\cdot\ell .
\]
In particular, $\partial_{e_i}f=f_{x_i}$. For a composite function such as $A_i(v_{x_i})$, we write $\partial_\ell[A_i(v_{x_i})]$ and $\big(A_i(v_{x_i})\big)_{x_j}$ for its derivatives. 
For a measurable set $E\subset\mathbb R^n$ with $0<|E|<\infty$ and $f\in L^1(E)$, we write
\[
 (f)_E:=\fint_Ef\,dx:=\frac1{|E|}\int_Ef\,dx ,
\]
and for $f\in L^\infty(E)$, we write $\osc_Ef:=\esssup_Ef-\essinf_Ef$. 
Throughout the paper, $c$ denotes a generic positive constant whose dependence on parameters is indicated in parentheses, and its value may change from line to line.

Let $2^*:=2n/(n-2)$ if $n\ge3$ and $2^*:=4$ if $n=2$. By the Sobolev inequality, we have
\begin{equation}\label{eq:sobolev}
 \left(\fint_{B_1}|\varphi|^{2^*}\,dx\right)^{\frac2{2^*}}\le c(n)\fint_{B_1}|\nabla\varphi|^2\, dx
 \qquad\text{for every }\varphi\in W^{1,2}_0(B_1).
\end{equation}
We also use the following standard lemma in De Giorgi's method (see, e.g., \cite{Giusti,DiB}).

\begin{lemma}\label{lem:fast}
Let $\{Y_j\}_{j=0}^\infty$ be a sequence of nonnegative numbers satisfying
\[
 Y_{j+1}\le c_0c_1^jY_j^{1+\kappa}\qquad\text{for every }j=0,1,2,\ldots,
\]
where $c_0>0$, $c_1>1$ and $\kappa>0$. If $Y_0\le c_0^{-1/\kappa}c_1^{-1/\kappa^2}$, then
$Y_j\le c_1^{-j/\kappa}Y_0$ for every $j$. In particular, $Y_j\to0$ as $j\to\infty$.
\end{lemma}

\subsection{Normalized equations}
In Section~\ref{sec:normalized-est}, we consider a class of equations which arise from \eqref{eq:model} by the intrinsic scaling in Section~\ref{sec:proof}. 
Let $\lambda_1,\ldots,\lambda_n\in\mathbb R$ be constants. 
For each $i=1,\ldots,n$, we define the function $A_i\in C^1(\mathbb R)$ and the closed interval $J_i\subset\mathbb R$ by 
\begin{equation}\label{eq:Ai}
 A_i(t):=\begin{cases}
  \max\{1,|\lambda_i|\}^{2-p_i}\,|t|^{p_i-2}t &\text{if }|\lambda_i|\le4,\\[3pt]
 |\lambda_i|^{2-p_i}\big(|\lambda_i+t|^{p_i-2}(\lambda_i+t)-|\lambda_i|^{p_i-2}\lambda_i\big)
 &\text{if }|\lambda_i|>4,
 \end{cases}
\end{equation}
and
\begin{equation}\label{eq:Ji}
 J_i:=\begin{cases}
 [\lambda_i-1,\,\lambda_i+1] &\text{if }|\lambda_i|\le4,\\
 [-1,1] &\text{if }|\lambda_i|>4.
 \end{cases}
\end{equation}
In both cases, $J_i\subset[-5,5]$. If $\lambda_i=0$, then $A_i(t)=|t|^{p_i-2}t$ is the $i$-th nonlinearity in \eqref{eq:model} and $J_i=[-1,1]$. 
In the proof of Lemma~\ref{lem:intrinsic}, $\lambda_i$ is the $i$-th partial derivative of $u$ at a point, divided by the scaling factor in the $x_i$-direction.

Let $\mathcal O\subset\mathbb R^n$ be an open set. We consider weak solutions
$v\in W^{1,\infty}_{\loc}(\mathcal O)$ of
\begin{equation}\label{eq:normalized}
 \sum_{i=1}^n\big(A_i(v_{x_i})\big)_{x_i}=0\quad\text{in }\mathcal O
 \quad\text{with}\quad v_{x_i}\in J_i\ \text{ a.e. in }\mathcal O
\end{equation}
that is,
\[
 \sum_{i=1}^n\int_{\mathcal O}A_i(v_{x_i})\varphi_{x_i}\,dx=0
 \qquad\text{for every }\varphi\in W^{1,1}_0(\mathcal O).
\]
In particular, 
\begin{equation}\label{eq:vxi}
|v_{x_i}|\le5 
\quad \text{and hence}\quad 
|\nabla v| \le 5\sqrt n 
\quad \text{a.e. in } \  \mathcal O.
\end{equation}
The class of equations \eqref{eq:normalized} is invariant under translations and dilations. 
Namely, if $v$ is a weak solution of \eqref{eq:normalized} in $\mathcal O$, then for any $x_0\in\mathbb R^n$ and $r>0$, the function $y\mapsto v(x_0+ry)/r$ is a weak solution of \eqref{eq:normalized}, with the same $A_i$ and $J_i$, in $\{y\in\mathbb R^n:x_0+ry\in\mathcal O\}$.

The two cases in \eqref{eq:Ai} correspond to two different behaviors of \eqref{eq:normalized} in
the $x_i$-direction. If $|\lambda_i|\le4$, then $A_i$ is a positive multiple of the $i$-th nonlinearity in
\eqref{eq:model}, and so \eqref{eq:normalized} degenerates in the $x_i$-direction on the set
$\{v_{x_i}=0\}$ when $p_i>2$. If $|\lambda_i|>4$, then $A_i(t)$ is, up to an additive constant, a
positive multiple of the $i$-th nonlinearity evaluated at $\lambda_i+t$, which stays away from zero for
$t\in J_i$, and so \eqref{eq:normalized} is nondegenerate in the $x_i$-direction. More precisely,
we have
\begin{equation}\label{eq:Aiupper}
 0\le A_i'(t)\le(p_n-1)2^{p_n-2}\qquad\text{for every }t\in J_i ,
\end{equation}
and, for every $0<\beta\le1$ and $t\in J_i$,
\begin{equation}\label{eq:ellipticity}
 |t|\ge \beta\quad\Longrightarrow\quad A_i'(t)\ge(\beta/4)^{p_n-2}.
\end{equation}
Indeed, if $|\lambda_i|\le4$, then
\[
 A_i'(t)=(p_i-1)\bigg(\frac{|t|}{\max\{1,|\lambda_i|\}}\bigg)^{p_i-2},
\]
where $|t|\le|\lambda_i|+1\le2\max\{1,|\lambda_i|\}$ for $t\in J_i$, and
$|t|/\max\{1,|\lambda_i|\}\ge \beta/4$ if $|t|\ge \beta$. If $|\lambda_i|>4$, then
\[
 A_i'(t)=(p_i-1)\bigg(\frac{|\lambda_i+t|}{|\lambda_i|}\bigg)^{p_i-2},
\]
where $3/4\le|\lambda_i+t|/|\lambda_i|\le5/4$ for $t\in J_i=[-1,1]$. Since $p_i-1\ge1$, $\beta/4<1$
and $p_i\le p_n$, this proves \eqref{eq:Aiupper} and \eqref{eq:ellipticity}. In particular,
$A_i'>0$ in $J_i$ except at most at $t=0$, and so $A_i$ is strictly increasing on $J_i$.

%%%%%%%%%%%%%%%%%%%%%%%%%%%%%%%%%%%%%%%%%%%%%%%%%%%%%%%%%%%%%%%%%%%%%%%%%%%%%%%%%%%%%%%%%%%%%%%%%%%%%%%%%%%%%%%%%%%%%%%%%%%%%%%%%%%%%%%%%%%%%%%%%%%%%%%%%%%%%%%%%%%%%%
%%%%%%%%%%%%%%%%%%%%%%%%%%%%%%%%%%%%%%%%%%%%%%%%%%%%%%%%%%%%%%%%%%%%%%%%%%%%%%%%%%%%%%%%%%%%%%%%%%%%%%%%%%%%%%%%%%%%%%%%%%%%%%%%%%%%%%%%%%%%%%%%%%%%%%%%%%%%%%%%%%%%%%

\section{Estimates for normalized equations}\label{sec:normalized-est}

Throughout this section, $\mathcal O\subset\mathbb R^n$ is an open set and
$v\in W^{1,\infty}_{\loc}(\mathcal O)$ is a weak solution of \eqref{eq:normalized} in $\mathcal O$.
We prove Caccioppoli-type inequalities in Section~\ref{sec:caccioppoli}, apply De Giorgi's method in Section~\ref{sec:degiorgi}, and obtain a reduction of the oscillation in Section~\ref{sec:oscillation}.

\subsection{Caccioppoli-type inequalities}\label{sec:caccioppoli}
We first prove Caccioppoli inequalities for the directional derivatives of the nonlinearities
$A_i(v_{x_i})$ on the level sets of $\sigma-\partial_\ell v$, where $\sigma\in\mathbb R$ and
$\ell\in\mathbb R^n$.

\begin{lemma}\label{lem:dq}
For every $i=1,\ldots,n$, we have $A_i(v_{x_i})\in W^{1,2}_{\loc}(\mathcal O)$. Moreover, for
every $\ell\in\mathbb R^n$, $\sigma,k\in\mathbb R$ and $\eta\in C^\infty_0(\mathcal O)$,
\begin{equation}\label{eq:dq-lower}
 \int_{\{\sigma-\partial_\ell v<k\}}\eta^2\big|\partial_\ell[A_i(v_{x_i})]\big|^2\,dx
 \le c\int_{\mathcal O}(k-\sigma+\partial_\ell v)_+^2|\nabla\eta|^2\,dx
 \end{equation}
 and
 \begin{equation}\label{eq:dq-upper}
 \int_{\{\sigma-\partial_\ell v>k\}}\eta^2\big|\partial_\ell[A_i(v_{x_i})]\big|^2\,dx
 \le c\int_{\mathcal O}(\sigma-\partial_\ell v-k)_+^2|\nabla\eta|^2\,dx
\end{equation}
for every $i=1,\ldots,n$, where $c=c(p_n)>0$.
\end{lemma}

\begin{proof}
Fix an open set $D\Subset\mathcal O$ such that $\operatorname{supp}\eta \subset D$. For
$0<|h|<\operatorname{dist}(D,\partial\mathcal O)/(1+|\ell|)$ and a function $f$ on $\mathcal O$,
we write
\[
 \delta_hf(x):=\frac{f(x+h\ell)-f(x)}{h},\qquad x\in D .
\]
By the fundamental theorem of calculus, we have
\[
\delta_h[A_i(v_{x_i})]=b_i^h\,(\delta_hv)_{x_i},
\quad\text{where }\ 
b_i^h(x):=\int_0^1A_i'\big((1-\tau)v_{x_i}(x)+\tau v_{x_i}(x+h\ell)\big)\,d\tau.
\]
We note that $0\le b_i^h\le(p_n-1)2^{p_n-2}$ by \eqref{eq:Aiupper}, since $v_{x_i}(x)$ and
$v_{x_i}(x+h\ell)$ belong to the interval $J_i$ for a.e. $x\in D$. Let
$\varphi\in C^\infty_0(D)$. Testing the weak formulation of \eqref{eq:normalized} with $\varphi(\cdot-h\ell)$ and with $\varphi$, changing variables in the first integral, and subtracting these identities and dividing by $h$, we obtain
\begin{equation}\label{eq:dq-equation}
 \sum_{i=1}^n\int_D b_i^h\,(\delta_hv)_{x_i}\varphi_{x_i}\,dx
 = \sum_{i=1}^n\int_D \delta_h[A_i(v_{x_i})] \varphi_{x_i}\,dx =0 .
\end{equation}
Since $b_i^h(\delta_hv)_{x_i}\in L^\infty(D)$ for fixed $h$, \eqref{eq:dq-equation} also holds for every $\varphi\in W^{1,1}_0(D)$ by density.

We first take $\varphi=\eta^2(\sigma-\delta_hv-k)_+\in W^{1,\infty}_0(D)$ in \eqref{eq:dq-equation}. 
Since
\[
 \varphi_{x_j}=-\eta^2(\delta_hv)_{x_j}\mathbf 1_{\{\sigma-\delta_hv>k\}} +2\eta\eta_{x_j}(\sigma-\delta_hv-k)_+ ,
\]
by Young's inequality,
\[
 \begin{split}
 \int_{D\cap\{\sigma-\delta_hv>k\}}\eta^2\sum_{j=1}^nb_j^h|(\delta_hv)_{x_j}|^2\,dx
 &=2\int_D\eta\,(\sigma-\delta_hv-k)_+\sum_{j=1}^nb_j^h(\delta_hv)_{x_j}\eta_{x_j}\,dx\\
 &\le\frac12\int_{D\cap\{\sigma-\delta_hv>k\}}\eta^2\sum_{j=1}^nb_j^h|(\delta_hv)_{x_j}|^2\,dx\\
 &\qquad+2\int_D(\sigma-\delta_hv-k)_+^2\sum_{j=1}^nb_j^h\eta_{x_j}^2\,dx .
 \end{split}
\]
We absorb the first term on the right-hand side into the left-hand side. Then, using
\[
 \big|\delta_h[A_i(v_{x_i})]\big|^2=(b_i^h)^2|(\delta_hv)_{x_i}|^2
 \le(p_n-1)2^{p_n-2}\,b_i^h|(\delta_hv)_{x_i}|^2
 \]
 and
\[
\sum_{j=1}^nb_j^h\eta_{x_j}^2\le(p_n-1)2^{p_n-2}|\nabla\eta|^2,
\]
we obtain
\begin{equation}\label{eq:dq-h-upper}
\int_{D\cap\{\sigma-\delta_hv>k\}}\eta^2\big|\delta_h[A_i(v_{x_i})]\big|^2\,dx
\le 4(p_n-1)^22^{2(p_n-2)} \int_D(\sigma-\delta_hv-k)_+^2|\nabla\eta|^2\,dx .
\end{equation}
In the same way, taking $\varphi=-\eta^2(k-\sigma+\delta_hv)_+$ and
$\varphi=\eta^2(\sigma-\delta_hv)$ in \eqref{eq:dq-equation}, we obtain
\begin{equation}\label{eq:dq-h-lower}
 \int_{D\cap\{\sigma-\delta_hv<k\}}\eta^2\big|\delta_h[A_i(v_{x_i})]\big|^2\,dx
 \le 4(p_n-1)^22^{2(p_n-2)} \int_D(k-\sigma+\delta_hv)_+^2|\nabla\eta|^2\,dx
\end{equation}
and
\[\begin{aligned}
\int_D\eta^2\big|\delta_h[A_i(v_{x_i})]\big|^2\,dx
&\le  4(p_n-1)^22^{2(p_n-2)}\int_D|\sigma-\delta_hv|^2|\nabla\eta|^2\,dx\\
&\le 4(p_n-1)^22^{2(p_n-2)}\big(|\sigma|+5\sqrt n\,|\ell|\big)^2\int_D|\nabla\eta|^2\,dx ,
\end{aligned}\]
where we have used $|\delta_hv|\le \|\nabla v\|_{L^\infty(\mathcal{O})}|\ell| \le  5\sqrt n\,|\ell|$ in $D$ from \eqref{eq:vxi}.

We first show that $A_i(v_{x_i})\in W^{1,2}_{\loc}(\mathcal O)$. 
Let $D'\Subset\mathcal O$ be an open set, and choose an open set $D$ with $D'\Subset D\Subset\mathcal O$ and $\eta\in C^\infty_0(D)$ with $0\le\eta\le1$ and $\eta\equiv1$ on $D'$. Applying the last estimate with $\ell=e_j$ and $\sigma=0$, we obtain, with $h_0:=\operatorname{dist}(D,\partial\mathcal O)/2$,
\[
\sup_{0<|h|<h_0}\int_{D'}\big|\delta_h[A_i(v_{x_i})]\big|^2\, dx 
\le c(n,p_n)\int_D|\nabla\eta|^2\, dx<\infty,
\qquad j=1,\ldots,n,
\]
which implies that $A_i(v_{x_i})\in W^{1,2}(D')$ (see, e.g., \cite[Section~7.11]{GT}). 
As $D'$ is arbitrary, we have $A_i(v_{x_i})\in W^{1,2}_{\loc}(\mathcal O)$.

We next prove the estimates \eqref{eq:dq-lower} and \eqref{eq:dq-upper}. Let $\ell\in\mathbb R^n$ be fixed, and let $D$ be as in the beginning of the proof. Since
$A_i(v_{x_i})\in W^{1,2}_{\loc}(\mathcal O)$, we have
\[
\delta_h[A_i(v_{x_i})](x)=\int_0^1\partial_\ell [A_i(v_{x_i})] (x+\tau h\ell)\,d\tau
\qquad\text{for a.e. }x\in D,
\]
and hence, by the continuity of translations in $L^2$,
\[
\big\|\delta_h[A_i(v_{x_i})]-\partial_\ell [A_i(v_{x_i})] \big\|_{L^2(D)}
\le\sup_{|\tau|\le1}\big\|\partial_\ell [A_i(v_{x_i})](\cdot+\tau h\ell)-\partial_\ell [A_i(v_{x_i})]\big\|_{L^2(D)}\to 0
 \]
as $h\to 0^+$. 
Therefore, there exists a sequence $h_m\to0$ such that $\delta_{h_m}[A_i(v_{x_i})]\to\partial_\ell[A_i(v_{x_i})]$ a.e. in $D$. 
Moreover, since $v$ is locally Lipschitz, at almost every point $x\in D$,
\[
 \delta_hv(x)=\frac{v(x+h\ell)-v(x)}h\longrightarrow\nabla v(x)\cdot\ell=\partial_\ell v(x)
 \quad\text{as }\ h\to0^+ .
\]
Consequently, for a.e. $x\in D$ with $\sigma-\partial_\ell v(x)>k$, we have
$\sigma-\delta_{h_m}v(x)>k$ for all sufficiently large $m$, that is,
\[
 \liminf_{m\to\infty}\mathbf 1_{\{\sigma-\delta_{h_m}v>k\}}\,
 \eta^2\big|\delta_{h_m}[A_i(v_{x_i})]\big|^2
 \ge\mathbf 1_{\{\sigma-\partial_\ell v>k\}}\,\eta^2\big|\partial_\ell[A_i(v_{x_i})]\big|^2
 \qquad\text{a.e. in }D .
\]
Hence, by Fatou's lemma and \eqref{eq:dq-h-upper},
\[
\begin{split}
\int_{\{\sigma-\partial_\ell v>k\}}\eta^2\big|\partial_\ell[A_i(v_{x_i})]\big|^2\,dx
&\le\liminf_{m\to\infty}\int_{D\cap\{\sigma-\delta_{h_m}v>k\}} \eta^2\big|\delta_{h_m}[A_i(v_{x_i})]\big|^2\,dx\\
&\le c\,\liminf_{m\to\infty}\int_D(\sigma-\delta_{h_m}v-k)_+^2|\nabla\eta|^2\,dx\\
&=c\int_{\mathcal O}(\sigma-\partial_\ell v-k)_+^2|\nabla\eta|^2\,dx .
 \end{split}
\]
In the last step, we have used the dominated convergence theorem, which applies since
$(\sigma-\delta_{h_m}v-k)_+\to(\sigma-\partial_\ell v-k)_+$ a.e. in $D$ and
$(\sigma-\delta_{h_m}v-k)_+\le|\sigma|+|k|+5\sqrt n\,|\ell|$. This proves \eqref{eq:dq-upper}.
The same argument with \eqref{eq:dq-h-lower} in place of \eqref{eq:dq-h-upper} proves
\eqref{eq:dq-lower}.
\end{proof}

We next pass from the directional derivatives of the nonlinearities $A_i(v_{x_i})$ to the full
gradient of a truncation of $\sigma-\partial_\ell v$. In the following proposition, the set $I$ may
contain indices $i$ with $\ell_i=0$. This is needed when we apply the proposition to a single
partial derivative in Section~\ref{sec:oscillation}.

\begin{proposition}\label{prop:energy}
Let $B\subset\mathcal O$ be a ball, let $I\subset\{1,\ldots,n\}$ be a nonempty set, and let $\ell=(\ell_1,\dots,\ell_n)\in\{-1,0,1\}^n\subset \mathbb{R}^n$ with $\ell\neq (0,0,\dots,0)$ and $\ell_j=0$ for $j\notin I$. 
Let $\sigma\in\mathbb R$ with $|\sigma|\le5n+1$ and $0<\beta\le1$. 
Suppose that the function
\begin{equation}\label{w:def}
 w:=\sigma-\sum_{i\in I}\ell_iv_{x_i}
\end{equation}
satisfies
\begin{equation}\label{eq:cap1}
w\ge\sum_{j\notin I}|v_{x_j}|
\quad \text{a.e. in }\ B
\end{equation}
and
\begin{equation}\label{eq:cap2}
|v_{x_i}|\ge \beta\ \ \text{a.e. in }\ B\cap\{w<\beta\}\ \text{ for every }\ i\in I .
\end{equation}
Then $0\le w\le10n+1$ a.e. in $B$ and $\min\{w,\beta\}\in W^{1,2}_{\loc}(B)$. 

Moreover, for every $0<a<b<\beta$ and $\eta\in C^\infty_0(B)$, we have
\begin{align}
 \int_{B\cap\{w<a\}}\eta^2\big|\nabla\min\{w,\beta\}\big|^2dx
 &\le c\left(\frac b{b-a}\right)^2b^2\int_{B\cap\{w<b\}}|\nabla\eta|^2dx,\label{eq:energy-lower}\\
 \int_{B\cap\{w>b\}}\eta^2\big|\nabla\min\{w,\beta\}\big|^2dx
 &\le c\left(\frac b{b-a}\right)^2\int_{B\cap\{w>a\}}|\nabla\eta|^2dx\label{eq:energy-upper}
\end{align}
for some $c=c(n,p_n,\beta)>0$.
\end{proposition}

\begin{proof}
Since $|v_{x_i}|\le5$ and $|\sigma|\le5n+1$, with \eqref{eq:cap1}, we have $0\le w\le10n+1$. 
We divide the rest of the proof into three steps.

\textbf{Step 1 (Sobolev regularity of $\min\{w,\beta\}$).} Let $H:\mathbb R\to\mathbb R$ be the odd
function defined for $t\ge0$ by
\[
 H(t):=\begin{cases}
 0,&0\le t\le \beta/4,\\
 2t-\beta/2,&\beta/4<t<\beta/2,\\
 t,&t\ge \beta/2 .
 \end{cases}
\]
We first show that $H(v_{x_i})\in W^{1,2}_{\loc}(B)$ for every $i\in I$. Recall that
$A_i$ is strictly increasing on $J_i$. Let $s<t$ be in $J_i$, so that $[s,t]\subset J_i$.
Since $|H'|\le2$ and $H'(\tau)=0$ for $|\tau|<\beta/4$, while $A_i'(\tau)\ge(\beta/16)^{p_n-2}$ for
$\tau\in J_i$ with $|\tau|\ge \beta/4$ by \eqref{eq:ellipticity} with $\beta$ replaced by $\beta/4$, we have
\[
 |H(t)-H(s)|\le2\int_s^t\mathbf 1_{\{|\tau|\ge \beta/4\}}\,d\tau
 \le2\left(\frac{16}\beta\right)^{p_n-2}\big(A_i(t)-A_i(s)\big).
\]
Hence the map $A_i(t)\mapsto H(t)$ is well defined and Lipschitz continuous on
$A_i(J_i)$, and it extends to a Lipschitz function on $\mathbb R$. Since $v_{x_i}\in J_i$
a.e., the function $H(v_{x_i})$ is the composition of this function with
$A_i(v_{x_i})\in W^{1,2}_{\loc}(\mathcal O)$ (see Lemma~\ref{lem:dq}), and hence
$H(v_{x_i})\in W^{1,2}_{\loc}(B)\cap L^\infty(B)$.

Next, we set
\[
 \zeta:=\min\left\{1,\frac4\beta\Big(\min_{i\in I}|H(v_{x_i})|-\frac \beta2\Big)_+\right\}
 \in W^{1,2}_{\loc}(B)\cap L^\infty(B).
\]
Since $|H(t)|\le|t|$ and $H(t)=t$ for $|t|\ge \beta/2$, we have $H(v_{x_i})=v_{x_i}$ in $\{\zeta>0\}$
for every $i\in I$. On the other hand,  \eqref{eq:cap2} implies that
$\zeta=1$ in $B\cap\{w<\beta\}$. Consequently,
\[
 \min\{w,\beta\}=\beta-(\beta-w)_+ =\beta-\zeta\Big(\beta-\sigma+\sum_{i\in I}\ell_iH(v_{x_i})\Big)_+\qquad\text{a.e. in }B .
\]
Indeed, in $\{w<\beta\}$, we have $\zeta=1$ and $H(v_{x_i})=v_{x_i}$ for every $i\in I$, and hence $\beta-\sigma+\sum_{i\in I}\ell_iH(v_{x_i})=\beta-w$. 
In $\{w\ge \beta\}$, both $(\beta-w)_+$ and the last term vanish, since there either $\zeta=0$ or $H(v_{x_i})=v_{x_i}$ for every $i\in I$, in which case $\big(\beta-\sigma+\sum_{i\in I}\ell_iH(v_{x_i})\big)_+=(\beta-w)_+=0$.

\textbf{Step 2 (weak derivatives of $\min\{w,\beta\}$).} Let $i,m\in I$ and
$\varphi\in C^\infty_0(B)$. Since $\zeta\varphi\in W^{1,2}_0(B)$ and $\nabla v\in L^\infty(B)$, an
approximation of $\zeta\varphi$ by functions in $C^\infty_0(B)$ yields
\[
 \int_Bv_{x_m}(\zeta\varphi)_{x_i}\,dx=\int_Bv_{x_i}(\zeta\varphi)_{x_m}\,dx .
\]
Since $\nabla(\zeta\varphi)=0$ a.e. in $\{\zeta=0\}$ and $H(v_{x_m})=v_{x_m}$ in $\{\zeta>0\}$ for
every $m\in I$, we may replace $v_{x_m}$ and $v_{x_i}$ by $H(v_{x_m})$ and $H(v_{x_i})$,
respectively. Integrating by parts, we then obtain
\[
 \int_B\zeta\varphi\Big(\big(H(v_{x_m})\big)_{x_i}-\big(H(v_{x_i})\big)_{x_m}\Big)\,dx=0 .
\]
Since $\varphi$ is arbitrary, we have
\begin{equation}\label{eq:symmetry}
 \big(H(v_{x_m})\big)_{x_i}=\big(H(v_{x_i})\big)_{x_m}
 \quad\text{a.e. in }\{\zeta>0\}, \ \text{ in particular, a.e. in }B\cap\{w<\beta\}.
\end{equation}
Next, let $i\in I$. The functions $A_i\big(H(v_{x_i})\big)$ and $A_i(v_{x_i})$
belong to $W^{1,2}_{\loc}(B)$ and coincide in $\{w<\beta\}$, since $H(v_{x_i})=v_{x_i}$ there. Hence,
by the chain rule,
\begin{equation}\label{eq:chain}
 \big(A_i(v_{x_i})\big)_{x_j}=A_i'(v_{x_i})\big(H(v_{x_i})\big)_{x_j}
 \quad\text{a.e. in }B\cap\{w<\beta\},\quad j=1,\ldots,n .
\end{equation}
Since $\min\{w,\beta\}=\sigma-\sum_{m\in I}\ell_mH(v_{x_m})$ in $\{w<\beta\}$, it follows from
\eqref{eq:symmetry} and \eqref{eq:chain} that, for a.e. $x\in B\cap\{w<\beta\}$ and  for $i\in I$ and $j\notin I$,
\begin{equation}\label{eq:reconstruct}
\big(\min\{w,\beta\}\big)_{x_i}=-\frac{\partial_\ell[A_i(v_{x_i})]}{A_i'(v_{x_i})}
\quad\text{and}\quad
\big(\min\{w,\beta\}\big)_{x_j}=-\sum_{m\in I}\ell_m\frac{\big(A_m(v_{x_m})\big)_{x_j}}{A_m'(v_{x_m})}.
\end{equation}
Here, $A_i'(v_{x_i})\ge(\beta/4)^{p_n-2}$ a.e. in $B\cap\{w<\beta\}$ for every $i\in I$, by
\eqref{eq:cap2} and \eqref{eq:ellipticity}. 
Moreover, $\nabla\min\{w,\beta\}=0$ a.e. in $B\cap\{w\ge \beta\}$.

\textbf{Step 3 (proof of \eqref{eq:energy-lower} and \eqref{eq:energy-upper}).} Let $0<a<b<\beta$,
and set $\delta:=(b-a)/(4b)\in(0,1/4)$. Let $\ell'=\ell$, or $\ell'=\ell+\delta e_j$ for some $j\notin I$.
Then $\sigma-\partial_{\ell'}v=w$ or $\sigma-\partial_{\ell'}v=w-\delta v_{x_j}$, respectively, and so the condition \eqref{eq:cap1} implies
\[
 (1-\delta)w\le \sigma-\partial_{\ell'}v\le(1+\delta)w\qquad\text{a.e. in }B .
\]
Since $(1+\delta)a<(a+b)/2<(1-\delta)b$, we have, in $B$,
\[
 \begin{aligned}
 \{w<a\}&\subset\Big\{\sigma-\partial_{\ell'}v<\frac{a+b}2\Big\}\subset\{w<b\},\\
 \{w>b\}&\subset\Big\{\sigma-\partial_{\ell'}v>\frac{a+b}2\Big\}\subset\{w>a\}.
 \end{aligned}
\]
Moreover, $\big(\frac{a+b}2-\sigma+\partial_{\ell'}v\big)_+\le b$ and
$\big(\sigma-\partial_{\ell'}v-\frac{a+b}2\big)_+\le2w\le2(10n+1)$ in $B$. Hence, Lemma~\ref{lem:dq}
with $\ell'$ in place of $\ell$ and $k=(a+b)/2$ yields
\begin{equation}\label{eq:nonlinearity-lower}
 \int_{B\cap\{w<a\}}\eta^2\big|\partial_{\ell'}[A_i(v_{x_i})]\big|^2\,dx
 \le cb^2\int_{B\cap\{w<b\}}|\nabla\eta|^2\,dx
\end{equation}
and
\begin{equation}\label{eq:nonlinearity-upper}
 \int_{B\cap\{w>b\}}\eta^2\big|\partial_{\ell'}[A_i(v_{x_i})]\big|^2\,dx
 \le c\int_{B\cap\{w>a\}}|\nabla\eta|^2\,dx
\end{equation}
for every $i\in I$, where $c=c(n,p_n)$.

On the other hand, for $i\in I$ and $j\notin I$, we have
\[
 \big(A_i(v_{x_i})\big)_{x_j}=\frac{\partial_{\ell+\delta e_j}[A_i(v_{x_i})]-\partial_\ell[A_i(v_{x_i})]}{\delta}.
\]
Therefore, \eqref{eq:reconstruct} and the lower bound $A_i'(v_{x_i})\ge(\beta/4)^{p_n-2}$ imply that,
a.e. in $B\cap\{w<\beta\}$,
\[
\big|\nabla\min\{w,\beta\}\big|^2
\le\frac c{\delta^2}\sum_{i\in I}\bigg(\big|\partial_\ell[A_i(v_{x_i})]\big|^2+\sum_{j\notin I}\big|\partial_{\ell+\delta e_j}[A_i(v_{x_i})]\big|^2 \bigg)
\]
for some $c=c(n,p_n,\beta)$, where we have used $\delta<1$. 
Recall that $\nabla\min\{w,\beta\}=0$ a.e. in $B\cap\{w\ge \beta\}$ by Step~2, and that $\{w<a\}\subset\{w<\beta\}$. 
Hence, integrating the last inequality over $B\cap\{w<a\}$ and using \eqref{eq:nonlinearity-lower}, we obtain \eqref{eq:energy-lower}. 
Similarly, integrating it over $B\cap\{b<w<\beta\}$ and using \eqref{eq:nonlinearity-upper}, we obtain \eqref{eq:energy-upper}. 
In both cases, we have also used $\delta^{-2}=16b^2/(b-a)^2$.
\end{proof}

%%%%%%%%%%%%%%%%%%%%%%%%%%%%%%%%%%%%%%%%%%%%%%%%%%%%%%%%%%%%%%%%%%%%%%%%%%%%%%%%%%%%%%%%%%%%%%%%%%%%%%%%%%%%%%%%%%%%%%%%%%%%%%%%%%%%%%%%%%%%%%%%%%%%%%%%%%%%%%%%%%%%%%
%%%%%%%%%%%%%%%%%%%%%%%%%%%%%%%%%%%%%%%%%%%%%%%%%%%%%%%%%%%%%%%%%%%%%%%%%%%%%%%%%%%%%%%%%%%%%%%%%%%%%%%%%%%%%%%%%%%%%%%%%%%%%%%%%%%%%%%%%%%%%%%%%%%%%%%%%%%%%%%%%%%%%%

\subsection{A De Giorgi-type lemma}\label{sec:degiorgi}

In this subsection, we apply De Giorgi's method (see, e.g., \cite{Giusti,DiB}) to the energy estimates in Proposition~\ref{prop:energy}. 
We note that the factor $b^2$ in \eqref{eq:energy-lower} makes the constant $\nu_-$ in Step~2 below independent of the level $k$.

\begin{lemma}\label{lem:degiorgi}
Let $v\in W^{1,\infty}_{\loc}(\mathcal O)$ be a weak solution of \eqref{eq:normalized} in an open set $\mathcal O\subset\mathbb R^n$, and let $B_{2r}=B_{2r}(x_0)\subset\mathcal O$. 
Assume that $I$, $\ell$, $\sigma$ and $w$ are as in Proposition~\ref{prop:energy}, and that \eqref{eq:cap1} and \eqref{eq:cap2} hold with $B=B_{2r}$ and $\beta\in(0,1)$. 
Then for every $t\in(0,1)$, there exists a constant $\mu=\mu(n,p_n,\beta,t)>0$ such that
\begin{equation}\label{eq:degiorgi}
\essinf_{B_{r/2}}w\le\mu\quad\Longrightarrow\quad\esssup_{B_{r/2}}w\le t .
\end{equation}
\end{lemma}

\begin{proof}
By the invariance of \eqref{eq:normalized} under translations and dilations (see Section~\ref{sec:prelim}), we may assume that $x_0=0$ and $r=1$. 
Indeed, the function $y\mapsto v(x_0+ry)/r$ is a weak solution of \eqref{eq:normalized} in $B_2$, with the same $A_i$ and $J_i$, and the function corresponding to $w$ is $y\mapsto w(x_0+ry)$.
We divide the proof into three steps.

\textbf{Step 1 (an upper bound from a small upper level set).} Let $0<k<\beta/2$. We claim that there
exists $\nu_+=\nu_+(n,p_n,\beta,k)>0$ such that
\begin{equation}\label{eq:DG-upper}
 |B_1\cap\{w>k\}|\le\nu_+|B_1|\quad\Longrightarrow\quad w\le2k\ \ \text{a.e. in }B_{1/2}.
\end{equation}
For $j=0,1,2,\ldots$, let
\[
 r_j:=\frac{1+2^{-j}}2,\qquad k_j:=(2-2^{-j})k,\qquad
 Y_j:=\frac{|B_{r_j}\cap\{w>k_j\}|}{|B_1|},
\]
and let $\eta_j\in C^\infty_0(B_{r_j})$ be a cut-off function such that $0\le\eta_j\le1$, $\eta_j\equiv1$ on $B_{r_{j+1}}$ and $|\nabla\eta_j|\le c2^j$. 
Let $a:=k_j$ and $b:=(k_j+k_{j+1})/2$. Since $b-a=2^{-j-2}k$ and $b<2k<\beta$, we have
$b/(b-a)\le2^{j+3}$. Moreover, $(\min\{w,\beta\}-b)_+\in W^{1,2}_{\loc}(B_2)$ with
$\nabla(\min\{w,\beta\}-b)_+=\mathbf 1_{\{w>b\}}\nabla\min\{w,\beta\}$ a.e., and
$0\le(\min\{w,\beta\}-b)_+\le1$. Hence, applying \eqref{eq:energy-upper} with $B=B_2$ and
$\eta=\eta_j$, we obtain
\[
\begin{split}
&\int_{B_1}\big|\nabla\big[\eta_j(\min\{w,\beta\}-b)_+\big]\big|^2\, dx\\
&\le2\int_{B_{r_j}\cap\{w>b\}}\eta_j^2\big|\nabla\min\{w,\beta\}\big|^2\, dx +2\int_{B_{r_j}\cap\{w>k_j\}}|\nabla\eta_j|^2\, dx\\
&\le c\left(\frac b{b-a}\right)^2\int_{B_{r_j}\cap\{w>k_j\}}|\nabla\eta_j|^2\, dx +2\int_{B_{r_j}\cap\{w>k_j\}}|\nabla\eta_j|^2\, dx\\
&\le c\,2^{4j}\,|B_{r_j}\cap\{w>k_j\}|
\end{split}
\]
for some $c=c(n,p_n,\beta)$, where we have used $\operatorname{supp}\eta_j\subset B_{r_j}$ and
$|\nabla\eta_j|\le c2^j$.
On the other hand, $\eta_j(\min\{w,\beta\}-b)_+\ge k_{j+1}-b=2^{-j-2}k$ in $B_{r_{j+1}}\cap\{w>k_{j+1}\}$. 
Therefore, the Sobolev inequality \eqref{eq:sobolev} implies
\[
 (2^{-j-2}k)^2\,Y_{j+1}^{2/2^*}
 \le\left(\fint_{B_1}\big|\eta_j(\min\{w,\beta\}-b)_+\big|^{2^*}\,dx\right)^{\frac2{2^*}}
 \le c\,2^{4j}\,Y_j ,
\]
that is,
\[
 Y_{j+1}\le\left(\frac c{k^2}\right)^{\frac{2^*}2}2^{3\cdot2^*j}\,Y_j^{\frac{2^*}2}.
\]
We now apply Lemma~\ref{lem:fast} with $c_0=(c/k^2)^{2^*/2}$, $c_1=2^{3\cdot2^*}$ and $\kappa=2^*/2-1>0$. 
Then $Y_j\to0$ as $j\to\infty$, provided that $Y_0=|B_1\cap\{w>k\}|/|B_1|\le\nu_+:=c_0^{-1/\kappa}c_1^{-1/\kappa^2}$. 
Since $B_{1/2}\cap\{w>2k\}\subset B_{r_j}\cap\{w>k_j\}$ for every $j$, this proves \eqref{eq:DG-upper}.

\textbf{Step 2 (a lower bound from a small lower level set).} We claim that there exists
$\nu_-=\nu_-(n,p_n,\beta)>0$ such that, for every $0<k<\beta$,
\begin{equation}\label{eq:DG-lower}
 |B_1\cap\{w<k\}|\le\nu_-|B_1|\quad\Longrightarrow\quad w\ge k/2\ \ \text{a.e. in }B_{1/2}.
\end{equation}
Let $r_j$ and $\eta_j$ be as in Step~1, and let
\[
 k_j:=\frac{1+2^{-j}}2k
 \qquad\text{and}\qquad
 Y_j:=\frac{|B_{r_j}\cap\{w<k_j\}|}{|B_1|}.
\]
We apply \eqref{eq:energy-lower} with $a=(k_j+k_{j+1})/2$ and $b=k_j$. 
Then $b-a=2^{-j-3}k$, $b/(b-a)\le2^{j+3}$ and $b\le k<\beta$. 
Since $a<\beta$, we have $(a-w)_+=(a-\min\{w,\beta\})_+\in W^{1,2}_{\loc}(B_2)$ with $\nabla(a-w)_+=-\mathbf 1_{\{w<a\}}\nabla\min\{w,\beta\}$ a.e.
Using $0\le(a-w)_+\le k$, we obtain
\[
 \begin{split}
 \int_{B_1}\big|\nabla[\eta_j(a-w)_+]\big|^2dx
 &\le2\int_{B_{r_j}\cap\{w<a\}}\eta_j^2\big|\nabla\min\{w,\beta\}\big|^2dx+2k^2\int_{B_{r_j}\cap\{w<k_j\}}|\nabla\eta_j|^2dx\\
 &\le c\,2^{4j}k^2\,|B_{r_j}\cap\{w<k_j\}| .
 \end{split}
\]
Since $\eta_j(a-w)_+\ge a-k_{j+1}=2^{-j-3}k$ in $B_{r_{j+1}}\cap\{w<k_{j+1}\}$, the Sobolev inequality \eqref{eq:sobolev} implies
\[
 (2^{-j-3}k)^2\,Y_{j+1}^{2/2^*}\le c\,2^{4j}k^2\,Y_j
 \qquad\text{and hence}\qquad
 Y_{j+1}\le c^{\frac{2^*}2}2^{3\cdot2^*j}\,Y_j^{\frac{2^*}2},
\]
where $c=c(n,p_n,\beta)$ is independent of $k$. Hence, Lemma~\ref{lem:fast} with $c_0=c^{2^*/2}$, $c_1=2^{3\cdot2^*}$ and $\kappa=2^*/2-1$ shows that $Y_j\to0$ provided that $Y_0\le\nu_-:=c_0^{-1/\kappa}c_1^{-1/\kappa^2}$. 
Since $B_{1/2}\cap\{w<k/2\}\subset B_{r_j}\cap\{w<k_j\}$ for every $j$, this proves \eqref{eq:DG-lower}.

\textbf{Step 3 (decay of the measure of lower level sets).}
We apply Step~1 with $k:=\min\{\beta,t\}/4$, so that $k<\beta/2$ and
$2k<t$. If $|B_1\cap\{w>k\}|\le\nu_+|B_1|$, then $w\le2k<t$ a.e. in $B_{1/2}$ by
\eqref{eq:DG-upper}. Therefore, it suffices to show that there exists
$\mu=\mu(n,p_n,\beta,t)>0$ such that
\begin{equation}\label{eq:DG-step3}
 |B_1\cap\{w>k\}|>\nu_+|B_1|\quad\Longrightarrow\quad\essinf_{B_{1/2}}w>\mu .
\end{equation}
Assume that $|B_1\cap\{w>k\}|>\nu_+|B_1|$, and let $k_j:=2^{-j}k$ for $j=0,1,2,\ldots$. Let
$\eta\in C^\infty_0(B_2)$ be a cut-off function such that $0\le\eta\le1$, $\eta\equiv1$ on $B_1$
and $|\nabla\eta|\le2$. Applying \eqref{eq:energy-lower} with $a=k_j$ and $b=2k_j<\beta$, we have
\begin{equation}\label{eq:DG-strip}
 \int_{B_1\cap\{w<k_j\}}\big|\nabla\min\{w,\beta\}\big|^2\, dx\le c\,k_j^2|B_1|
\end{equation}
for some $c=c(n,p_n,\beta)$. We now consider the function
\[
 \varphi:=\min\big\{(k_j-\min\{w,\beta\})_+,\,k_j/2\big\}\in W^{1,2}(B_1).
\]
Then $\varphi=0$ in $\{w>k\}$, $\varphi=k_j/2$ in $\{w<k_{j+1}\}$, and $\nabla\varphi=-\mathbf 1_{\{k_{j+1}<w<k_j\}}\nabla\min\{w,\beta\}$ a.e. in $B_1$. 
In particular, $|\varphi(x)-\varphi(y)|=k_j/2$ for $x\in\{w<k_{j+1}\}$ and $y\in\{w>k\}$. 
Therefore, by Poincar\'e's inequality, we have
\[
 \begin{split}
 \nu_+\frac{k_j}2\,\frac{|B_1\cap\{w<k_{j+1}\}|}{|B_1|}
 &\le\fint_{B_1}\fint_{B_1}|\varphi(x)-\varphi(y)|\,dx\,dy\\
 &\le2\fint_{B_1}\big|\varphi-(\varphi)_{B_1}\big|\,dx
 \le c(n)\fint_{B_1}|\nabla\varphi|\,dx .
 \end{split}
\]
Moreover, H\"older's inequality and \eqref{eq:DG-strip} yield
\[
 \begin{split}
 \fint_{B_1}|\nabla\varphi|\,dx
 &\le\left(\frac1{|B_1|}\int_{B_1\cap\{w<k_j\}}\big|\nabla\min\{w,\beta\}\big|^2dx\right)^{\frac12}
 \left(\frac{|B_1\cap\{k_{j+1}<w<k_j\}|}{|B_1|}\right)^{\frac12}\\
 &\le c\,k_j\left(\frac{|B_1\cap\{k_{j+1}<w<k_j\}|}{|B_1|}\right)^{\frac12}.
 \end{split}
\]
Combining the last two estimates, we obtain
\[
 \nu_+^2\left(\frac{|B_1\cap\{w<k_{j+1}\}|}{|B_1|}\right)^2
 \le c\,\frac{|B_1\cap\{k_{j+1}<w<k_j\}|}{|B_1|}.
\]
Let $m\in\mathbb N$. We sum this inequality over $j=0,\ldots,m-1$. 
Since $\{w<k_{j+1}\}\supset\{w<k_m\}$ for $j\le m-1$ and the sets $\{k_{j+1}<w<k_j\}$ are pairwise
disjoint, we have
\[
 m\,\nu_+^2\left(\frac{|B_1\cap\{w<2^{-m}k\}|}{|B_1|}\right)^2\le c
\]
for some $c=c(n,p_n,\beta)$. 
We now fix the smallest integer $m$ such that $m>c\,\nu_+^{-2}\nu_-^{-2}$, which depends only on $n$, $p_n$, $\beta$ and $t$. 
Then $|B_1\cap\{w<2^{-m}k\}|\le\nu_-|B_1|$, and hence \eqref{eq:DG-lower} with $k$ replaced by $2^{-m}k$ yields $w\ge2^{-m-1}k$ a.e. in $B_{1/2}$.
This proves \eqref{eq:DG-step3} with $\mu:=2^{-m-2}k$.

Finally, if $\essinf_{B_{1/2}}w\le\mu$, then $|B_1\cap\{w>k\}|\le\nu_+|B_1|$ by \eqref{eq:DG-step3}, and hence $\esssup_{B_{1/2}}w\le2k<t$ by \eqref{eq:DG-upper}. 
This completes the proof.
\end{proof}

%%%%%%%%%%%%%%%%%%%%%%%%%%%%%%%%%%%%%%%%%%%%%%%%%%%%%%%%%%%%%%%%%%%%%%%%%%%%%%%%%%%%%%%%%%%%%%%%%%%%%%%%%%%%%%%%
%%%%%%%%%%%%%%%%%%%%%%%%%%%%%%%%%%%%%%%%%%%%%%%%%%%%%%%%%%%%%%%%%%%%%%%%%%%%%%%%%%%%%%%%%%%%%%%%%%%%%%%%%%%%%%%%

\subsection{Reduction of the oscillation}\label{sec:oscillation}

In this subsection, we prove that the oscillation of every partial derivative of a weak solution of \eqref{eq:normalized} is at most $1/2$ on a smaller ball. 
To this end, we apply Lemma~\ref{lem:degiorgi} twice. 
We first choose a directional derivative $\partial_\ell v$ with $\ell\in\{-1,0,1\}^n\subset \mathbb R^n$ such that the difference between $\esssup_{B_\rho}\sum_{i=1}^n |v_{x_i}|$ and $\partial_\ell v$ controls the remaining partial derivatives.
This gives a ball on which the partial derivatives $v_{x_i}$ with $\ell_i\ne0$ are bounded away from zero. On that ball, we apply Lemma~\ref{lem:degiorgi} to each of these partial derivatives separately.

The overall structure is similar to that of the classical proof of the $C^{1,\alpha}$ regularity for the $p$-Laplace equation, which is based on the alternative between a degenerate and a nondegenerate regime (see, e.g., \cite{DiB}). 
However, since a lower bound for $|\nabla v|$ does not give ellipticity in every direction, we need to determine the set of nondegenerate directions by choosing $\ell$ with the smallest number of nonzero components for which $\esssup\partial_\ell v$ is close to $\esssup\sum_{i}|v_{x_i}|$ (Step~2), together with a choice of the radius that works for
all $\ell\in\{-1,0,1\}^n\subset \mathbb R^n$ simultaneously (Step~1).

\begin{proposition}\label{prop:osc}
There exists a constant $\theta=\theta(n,p_n)\in(0,1/4)$ such that every weak solution $v$ of
\eqref{eq:normalized} in $\mathcal O=B_1$ satisfies
\[
 \osc_{B_\theta}v_{x_i}\le\frac12\qquad\text{for every }\ i=1,\ldots,n .
\]
In particular, $\theta$ is independent of the constants $\lambda_i$ in \eqref{eq:Ai}.
\end{proposition}

\begin{proof}
Recall that $|v_{x_i}|\le5$ a.e. in $B_1$, since $J_i\subset[-5,5]$. For $\beta,t\in(0,1)$, we denote by $\mu(\beta,t)=\mu(n,p_n,\beta,t)>0$ the constant given in
Lemma~\ref{lem:degiorgi}.

\textbf{Step 1 (choice of the levels and the radius).}
Let $\tau_0:=1/8$, and for $k=1,\ldots,n$, we define successively
\[
 h_k:=\frac18\min\Big\{\tau_{k-1},\,\mu\Big(\frac{\tau_{k-1}}4,\frac14\Big)\Big\}
 \qquad\text{and}\qquad
 \tau_k:=\frac18\min\Big\{h_k,\,\mu\Big(\frac{\tau_{k-1}}4,h_k\Big)\Big\}.
\]
Then $\tau_k$ and $h_k$ depend only on $n$ and $p_n$, and $0<\tau_n\le\tau_k<h_k<\tau_{k-1}/4$ for $k=1,\ldots,n$. 
In particular,
\begin{equation}\label{eq:osc-levels}
 \tau_k+\tau_n\le2\tau_k<\mu\Big(\frac{\tau_{k-1}}4,h_k\Big)
 \qquad\text{and}\qquad
 h_k+\tau_n\le2h_k<\mu\Big(\frac{\tau_{k-1}}4,\frac14\Big).
\end{equation}

For $\ell\in\{-1,0,1\}^n$, we have $|\partial_\ell v|\le5n$ a.e. in $B_1$, and $\esssup_{B_r}\partial_\ell v$ is nondecreasing in $r$. 
Let $q$ be the smallest integer such that $q>10n\,3^n/\tau_n$. 
Then $q$ depends only on $n$ and $p_n$. 
For each $\ell\in\{-1,0,1\}^n$, we have
\[
 \sum_{j=0}^{q-1}\Big(\esssup_{B_{16^{-j}}}\partial_\ell v-\esssup_{B_{16^{-j-1}}}\partial_\ell v\Big)
 =\esssup_{B_1}\partial_\ell v-\esssup_{B_{16^{-q}}}\partial_\ell v\le10n .
\]
Summing over the $3^n$ vectors $\ell\in\{-1,0,1\}^n$, we see that there exists
$j_0\in\{0,\ldots,q-1\}$ such that
\[
 \sum_{\ell\in\{-1,0,1\}^n}\Big(\esssup_{B_{\rho}}\partial_\ell v
 -\esssup_{B_{\rho/16}}\partial_\ell v\Big)\le\frac{10n\,3^n}q<\tau_n , 
 \qquad \text{where }\ \rho:=16^{-j_0}.
\]
Since each term in the sum over $\ell$ above is nonnegative, each of them
is less than $\tau_n$. Hence, by the monotonicity of $r\mapsto\esssup_{B_r}\partial_\ell v$, we obtain
\begin{equation}\label{eq:osc-radius}
 0\le\esssup_{B_\rho}\partial_\ell v-\esssup_{B_r}\partial_\ell v\le\tau_n
 \quad\text{for every }r\in[\rho/16,\rho]\ \text{ and }\ \ell\in\{-1,0,1\}^n .
\end{equation}

\textbf{Step 2 (choice of the direction).} For $k=0,1,\ldots,n$, let
\[
 m_k:=\max\Big\{\esssup_{B_\rho}\partial_\ell v:\ \ell\in\{-1,0,1\}^n,\ \#\{i:\ell_i\ne0\}\le k\Big\}.
\]
Then $m_0=0$ and $m_n=\esssup_{B_\rho}\sum_{i=1}^n|v_{x_i}|$, since $\sum_{i=1}^n|v_{x_i}|=\max_{\ell\in\{-1,0,1\}^n}\partial_\ell v$. If $m_n\le1/8$, then $|v_{x_i}|\le1/8$ a.e. in $B_\rho$ for every $i$, and hence $\osc_{B_{16^{-q}}}v_{x_i}\le1/4$.
Therefore, we may assume that $m_n>1/8=\tau_0$. Let $k$ be the smallest integer in $\{1,\ldots,n\}$ such that $m_n-m_k\le\tau_k$; such $k$ exists since $m_n-m_n=0$. 
Then
\begin{equation}\label{eq:Mk}
 m_{k-1}<m_n-\tau_{k-1}<m_n-\tau_k\le m_k .
\end{equation}
Indeed, the first inequality follows from the minimality of $k$ if $k\ge2$, and from $m_0=0$ and
$m_n>\tau_0$ if $k=1$. 
We choose $\ell\in\{-1,0,1\}^n$ with $\#\{i:\ell_i\ne0\}\le k$ and $\esssup_{B_\rho}\partial_\ell v=m_k$, and set $I:=\{i:\ell_i\ne0\}$. 
Since $m_{k-1}<m_k$, the set $I$ has exactly $k$ elements. 
Let
\[
 w:=m_n-\sum_{i\in I}\ell_iv_{x_i}.
\]
By the definition of $m_n$, we have
\[
 w\ge\sum_{j\notin I}|v_{x_j}|+\sum_{i\in I}\big(|v_{x_i}|-\ell_iv_{x_i}\big)
 \ge\sum_{j\notin I}|v_{x_j}|\qquad\text{a.e. in }\ B_\rho .
\]
Moreover, for every $i\in I$, the function $\sum_{j\in I\setminus\{i\}}\ell_jv_{x_j}$ is bounded above by $m_{k-1}$ a.e. in $B_\rho$, and so \eqref{eq:Mk} implies
\[
 \ell_iv_{x_i}=m_n-w-\sum_{j\in I\setminus\{i\}}\ell_jv_{x_j}\ge m_n-m_{k-1}-w>\tau_{k-1}-w
 \qquad\text{a.e. in }\ B_\rho .
\]
In particular, $|v_{x_i}|>3\tau_{k-1}/4$ a.e. in $B_\rho\cap\{w<\tau_{k-1}/4\}$ for every $i\in I$. 
Since $0\le m_n\le5n$, the conditions \eqref{eq:cap1} and \eqref{eq:cap2} hold in $B=B_\rho$ with $\sigma=m_n$ and $\beta=\tau_{k-1}/4$.

\textbf{Step 3 (reduction of the oscillation).} By \eqref{eq:osc-radius} with $r=\rho/4$ and by
the choice of $\ell$ and $k$,
\[
 \essinf_{B_{\rho/4}}w=m_n-\esssup_{B_{\rho/4}}\partial_\ell v
 \le m_n-\esssup_{B_\rho}\partial_\ell v+\tau_n=m_n-m_k+\tau_n\le\tau_k+\tau_n .
\]
Hence, by \eqref{eq:osc-levels}, we can apply Lemma~\ref{lem:degiorgi} with $B_{2r}=B_\rho$,
$\beta=\tau_{k-1}/4$ and $t=h_k$, to obtain $w\le h_k$ a.e. in $B_{\rho/4}$. Combining this with the
two estimates in Step~2, we obtain
\begin{equation}\label{eq:osc-active}
 \sum_{j\notin I}|v_{x_j}|\le h_k
 \quad\text{and}\quad
 \ell_iv_{x_i}>\tau_{k-1}-h_k>\frac34\tau_{k-1} \quad\text{a.e. in }\ B_{\rho/4}, \ \ \text{where }\ i\in I.
\end{equation}
In particular, $\osc_{B_{\rho/4}}v_{x_j}\le2h_k<1/4$ for every $j\notin I$.

Now fix $i\in I$. We apply Lemma~\ref{lem:degiorgi} again, with the same set $I$, the direction
$e_i$ in place of $\ell$, and $\sigma=\esssup_{B_\rho}v_{x_i}+h_k$, that is, to the function
\[
 \esssup_{B_\rho}v_{x_i}+h_k-v_{x_i}.
\]
The constant $h_k$ is added so that \eqref{eq:cap1} holds. Indeed, by
\eqref{eq:osc-active},
\[
 \esssup_{B_\rho}v_{x_i}+h_k-v_{x_i}\ge h_k\ge\sum_{j\notin I}|v_{x_j}|
 \qquad\text{a.e. in }\ B_{\rho/4}.
\]
Moreover, \eqref{eq:osc-active} implies that $|v_{x_l}|>3\tau_{k-1}/4$ a.e. in $B_{\rho/4}$ for
every $l\in I$, and we have $|\sigma|\le5+h_k\le5n+1$. Hence, \eqref{eq:cap1} and \eqref{eq:cap2} hold in $B=B_{\rho/4}$
with $\beta=\tau_{k-1}/4$. On the other hand, by \eqref{eq:osc-radius} with $\ell=e_i$ and $r=\rho/16$,
and by \eqref{eq:osc-levels},
\[
 \essinf_{B_{\rho/16}}\Big(\esssup_{B_\rho}v_{x_i}+h_k-v_{x_i}\Big)
 =\esssup_{B_\rho}v_{x_i}-\esssup_{B_{\rho/16}}v_{x_i}+h_k\le\tau_n+h_k
 <\mu\Big(\frac{\tau_{k-1}}4,\frac14\Big).
\]
Therefore, Lemma~\ref{lem:degiorgi} with $B_{2r}=B_{\rho/4}$, $\beta=\tau_{k-1}/4$ and $t=1/4$ yields
\[
 \esssup_{B_\rho}v_{x_i}+h_k-v_{x_i}\le\frac14\qquad\text{a.e. in }\ B_{\rho/16},
\]
which implies
\[
 \osc_{B_{\rho/16}}v_{x_i}\le\esssup_{B_\rho}v_{x_i}-\essinf_{B_{\rho/16}}v_{x_i}
 \le\frac14-h_k<\frac14 .
\]
Since $B_{16^{-q}}\subset B_{\rho/16}$, we have proved that $\osc_{B_{16^{-q}}}v_{x_i}\le1/4$ for
every $i=1,\ldots,n$. Therefore, the proposition holds with $\theta:=16^{-q}$.
\end{proof}

\section{\texorpdfstring{Proof of Theorem~\ref{thm:main}}{Proof of the main theorem}}\label{sec:proof}

In this section, we prove Theorem~\ref{thm:main} by iterating Proposition~\ref{prop:osc}. Since
the exponents $p_i$ may be different, we rescale each coordinate separately, according to the
size of the corresponding partial derivative, in the spirit of the intrinsic scaling of
DiBenedetto~\cite{DiB}. In this way, the rescaled equations belong to the class
\eqref{eq:normalized} at every step of the iteration.

\subsection{Intrinsic scaling}\label{sec:intrinsic}
Throughout this section, $u\in W^{1,\infty}_{\loc}(\Omega)$ is a local weak solution of
\eqref{eq:model}, and $\theta=\theta(n,p_n)\in(0,1/4)$ is the constant given in
Proposition~\ref{prop:osc}. For a Lebesgue point $z\in\Omega$ of $\nabla u$, we write
\[
 \nabla u(z)=\big(u_{x_1}(z),\ldots,u_{x_n}(z)\big):=\lim_{r\to0}\fint_{B_r(z)}\nabla u\,dx .
\]
Let $z\in\Omega$ be such a point. For $\omega>0$ and $i=1,\ldots,n$, let $t_i(\omega)>0$ be the number
determined by
\begin{equation}\label{eq:intr-width}
 t_i(\omega)^2\max\big\{|u_{x_i}(z)|,t_i(\omega)\big\}^{p_i-2}=\omega .
\end{equation}
This is well defined, since the function $t\mapsto t^2\max\{|u_{x_i}(z)|,t\}^{p_i-2}$ is continuous and strictly increasing on $(0,\infty)$, with range $(0,\infty)$. 
More explicitly,
\[
 t_i(\omega)=\begin{cases}
 \omega^{1/p_i}&\text{if }\ |u_{x_i}(z)|^{p_i}\le \omega ,\\[2pt]
 \omega^{1/2}|u_{x_i}(z)|^{(2-p_i)/2}&\text{if }\ 0<\omega<|u_{x_i}(z)|^{p_i}.
 \end{cases}
\]
The two cases correspond to the degenerate and the nondegenerate regime in the $x_i$-direction, respectively. 
In the first case, $t_i(\omega)\ge|u_{x_i}(z)|$, and $t_i(\omega)$ is the natural scaling factor for the nonlinearity $|t|^{p_i-2}t$. 
In the second case, $t_i(\omega)<|u_{x_i}(z)|$, and $t_i(\omega)$ is the scaling factor for the linearized equation, whose coefficient in the $x_i$-direction is comparable to $|u_{x_i}(z)|^{p_i-2}$.
In particular, $t_i(\omega)=\omega^{1/2}$ if $p_i=2$. For $s>0$ and $\omega>0$, we consider the ellipsoid
\begin{equation}\label{eq:ellipsoid}
 \mathcal E(s,\omega):=\bigg\{x\in\mathbb R^n:\ \sum_{i=1}^n\frac{t_i(\omega)^2(x_i-z_i)^2}{s^2}<1\bigg\},
\end{equation}
whose semiaxes are $s/t_1(\omega),\ldots,s/t_n(\omega)$.
Note that $t_i(\omega)$ depends on $|u_{x_i}(z)|$, and hence $\mathcal E(s,\omega)$ depends on $\nabla u(z)$.

The following lemma is the main step of the iteration. In its proof, we rescale $u$ on $\mathcal E(s,\omega)$ so that the rescaled function is a weak solution of \eqref{eq:normalized} in $B_1$ with $\lambda_i=u_{x_i}(z)/t_i(\omega)$, and then apply Proposition~\ref{prop:osc}.

\begin{lemma}\label{lem:intrinsic}
Let $z\in\Omega$ be a Lebesgue point of $\nabla u$, and let $s,\omega>0$ be such that $\mathcal E(s,\omega)\subset\Omega$ and
\begin{equation}\label{eq:intr-assumed}
 |u_{x_i}-u_{x_i}(z)|\le t_i(\omega)\qquad\text{a.e. in }\ \mathcal E(s,\omega),
 \quad i=1,\ldots,n .
\end{equation}
Then $\mathcal E(\theta s/2,\omega/4)\subset\mathcal E(\theta s,\omega)$ and
\[
 |u_{x_i}-u_{x_i}(z)|\le t_i(\omega/4)\qquad\text{a.e. in }\ \mathcal E(\theta s/2,\omega/4),
 \quad i=1,\ldots,n .
\]
\end{lemma}

\begin{proof}
For $y\in B_1$, let $x=x(y)$ be given by $x_i:=z_i+sy_i/t_i(\omega)$, $i=1,\ldots,n$, and let $x\mapsto y(x)$ be its inverse. 
Then $y\mapsto x(y)$ maps $B_r$ onto $\mathcal E(rs,\omega)$ for every $0<r\le1$. 
For $i=1,\ldots,n$, we set
\[
 \lambda_i:=\frac{u_{x_i}(z)}{t_i(\omega)},
\]
and we let $A_i$ and $J_i$ be given by \eqref{eq:Ai} and \eqref{eq:Ji} with these constants.
Since $|u_{x_i}(z)|=t_i(\omega)|\lambda_i|$, the identity \eqref{eq:intr-width} reads $\omega=t_i(\omega)^{p_i}\max\{1,|\lambda_i|\}^{p_i-2}$, that is,
\begin{equation}\label{eq:intr-kappa}
 \frac{t_i(\omega)^{p_i}}\omega=\max\{1,|\lambda_i|\}^{2-p_i},\qquad i=1,\ldots,n .
\end{equation}
Let 
\[
N:=\{i:\ |\lambda_i|>4\}.
\] 
For $i\in N$, \eqref{eq:intr-assumed} implies $|u_{x_i}|\ge|u_{x_i}(z)|-t_i(\omega)>3t_i(\omega)$ a.e. in $\mathcal E(s,\omega)$, that is, \eqref{eq:model} is nondegenerate in the $x_i$-direction there. 
In these directions, we subtract the linear part of $u$ at $z$. Namely, we define
\[
 v(y):=\frac1s\Big(u(x(y))-u(z)-\sum_{i\in N}u_{x_i}(z)\big(x_i(y)-z_i\big)\Big),
 \qquad y\in B_1 .
\]
Then $v\in W^{1,\infty}(B_1)$ and, for a.e. $y\in B_1$,
\begin{equation}\label{eq:intr-v}
 v_{y_i}(y)=
 \begin{cases}
 \big(u_{x_i}(x(y))-u_{x_i}(z)\big)/t_i(\omega)&\text{if }\ i\in N,\\[2pt]
 u_{x_i}(x(y))/t_i(\omega)&\text{if }\ i\notin N.
 \end{cases}
\end{equation}
Since $u_{x_i}(z)/t_i(\omega)=\lambda_i$, it follows from \eqref{eq:intr-assumed} that $v_{y_i}\in J_i$ a.e. in $B_1$ for every $i$.

We next show that $v$ is a weak solution of \eqref{eq:normalized} in $B_1$. 
Let $\varphi\in C^\infty_0(B_1)$. 
We test \eqref{eq:model} with the function $x\mapsto\varphi(y(x))$.
Since $\partial_{x_i}[\varphi(y(x))]=\frac{t_i(\omega)}s\varphi_{y_i}(y(x))$ and $dx=s^n\big(t_1(\omega)\cdots t_n(\omega)\big)^{-1}dy$, dividing by the positive constant $s^{n-1}\omega\big(t_1(\omega)\cdots t_n(\omega)\big)^{-1}$, we obtain
\begin{equation}\label{eq:intr-test}
 \sum_{i=1}^n\int_{B_1}\frac{t_i(\omega)}\omega\,|u_{x_i}|^{p_i-2}u_{x_i}\,\varphi_{y_i}\,dy=0 ,
\end{equation}
where $u_{x_i}$ is evaluated at $x(y)$. Let $i\notin N$. 
Then $u_{x_i}=t_i(\omega)v_{y_i}$ by \eqref{eq:intr-v}, and hence, by \eqref{eq:intr-kappa},
\[
 \frac{t_i(\omega)}\omega\,|u_{x_i}|^{p_i-2}u_{x_i}
 =\frac{t_i(\omega)^{p_i}}\omega\,|v_{y_i}|^{p_i-2}v_{y_i}
 =A_i(v_{y_i}).
\]
Let $i\in N$. Then $u_{x_i}=t_i(\omega)(\lambda_i+v_{y_i})$ by \eqref{eq:intr-v}, and $\max\{1,|\lambda_i|\}=|\lambda_i|$. 
Hence, by \eqref{eq:intr-kappa},
\[
 \begin{split}
 \frac{t_i(\omega)}\omega\Big(|u_{x_i}|^{p_i-2}u_{x_i}-|u_{x_i}(z)|^{p_i-2}u_{x_i}(z)\Big)
 &=\frac{t_i(\omega)^{p_i}}\omega\Big(|\lambda_i+v_{y_i}|^{p_i-2}(\lambda_i+v_{y_i})-|\lambda_i|^{p_i-2}\lambda_i\Big)\\
 &=A_i(v_{y_i}).
 \end{split}
\]
Since $\int_{B_1}\varphi_{y_i}\,dy=0$, we may subtract the constant $t_i(\omega)|u_{x_i}(z)|^{p_i-2}u_{x_i}(z)/\omega$ in the $i$-th integral in \eqref{eq:intr-test} for every $i\in N$. 
Therefore,
\[
 \sum_{i=1}^n\int_{B_1}A_i(v_{y_i})\varphi_{y_i}\,dy=0 .
\]
Since $A_i(v_{y_i})$ is bounded, this identity also holds for every $\varphi\in W^{1,1}_0(B_1)$ by density. Thus $v$ is a weak solution of \eqref{eq:normalized} in $B_1$.

By Proposition~\ref{prop:osc}, we have $\osc_{B_\theta}v_{y_i}\le1/2$ for every $i$. 
Since $z$ is a Lebesgue point of $\nabla u$ and $x(0)=z$, the origin is a Lebesgue point of $\nabla v$. 
More precisely, let $v_{y_i}(0):=0$ if $i\in N$ and $v_{y_i}(0):=\lambda_i$ if $i\notin N$, so that, by \eqref{eq:intr-v},
\begin{equation}\label{eq:intr-shift}
 u_{x_i}(x(y))-u_{x_i}(z)=t_i(\omega)\big(v_{y_i}(y)-v_{y_i}(0)\big)
 \qquad\text{for a.e. }y\in B_1 .
\end{equation}
For sufficiently small $r>0$, the image of $B_r$ under $y\mapsto x(y)$ is contained in $B_{rs/\min_jt_j(\omega)}(z)$, and hence
\[
 \fint_{B_r}\big|v_{y_i}-v_{y_i}(0)\big|\,dy
 \le\frac1{t_i(\omega)}\left(\frac{\max_jt_j(\omega)}{\min_jt_j(\omega)}\right)^n
 \fint_{B_{rs/\min_jt_j(\omega)}(z)}|u_{x_i}-u_{x_i}(z)|\,dx\longrightarrow0
\]
as $r\to 0^+$. 
In particular, $\fint_{B_r}v_{y_i}\,dy\to v_{y_i}(0)$ as $r\to0^+$. 
Since $\essinf_{B_\theta}v_{y_i}\le\fint_{B_r}v_{y_i}\,dy\le\esssup_{B_\theta}v_{y_i}$ for every $0<r<\theta$, we have $\essinf_{B_\theta}v_{y_i}\le v_{y_i}(0)\le\esssup_{B_\theta}v_{y_i}$, and so
\[
 \big|v_{y_i}-v_{y_i}(0)\big|\le\osc_{B_\theta}v_{y_i}\le\frac12\qquad\text{a.e. in }\ B_\theta .
\]
Since $y\mapsto x(y)$ maps $B_\theta$ onto $\mathcal E(\theta s,\omega)$, it follows from \eqref{eq:intr-shift} that
\begin{equation}\label{eq:intr-improved}
 |u_{x_i}-u_{x_i}(z)|\le\frac12t_i(\omega)\qquad\text{a.e. in }\mathcal E(\theta s,\omega),\quad
 i=1,\ldots,n .
\end{equation}

We next prove that
\begin{equation}\label{eq:intr-ratios}
 \frac12t_i(\omega)\le t_i(\omega/4),\qquad i=1,\ldots,n .
\end{equation}
Since $p_i\ge2$ and $\max\{|u_{x_i}(z)|,t_i(\omega)/2\}\le\max\{|u_{x_i}(z)|,t_i(\omega)\}$, it follows
from \eqref{eq:intr-width} that
\[
 \Big(\frac{t_i(\omega)}2\Big)^2\max\Big\{|u_{x_i}(z)|,\frac{t_i(\omega)}2\Big\}^{p_i-2}\le\frac\omega4 .
\]
Since the left-hand side of \eqref{eq:intr-width} is strictly increasing in $t_i(\omega)$, this
implies \eqref{eq:intr-ratios}.

Finally, by \eqref{eq:intr-ratios}, the semiaxes of $\mathcal E(\theta s/2,\omega/4)$ satisfy
\[
 \frac{\theta s}{2\,t_i(\omega/4)}\le\theta\,\frac s{t_i(\omega)},\qquad i=1,\ldots,n,
\]
which implies $\mathcal E(\theta s/2,\omega/4)\subset\mathcal E(\theta s,\omega)$. Hence, by
\eqref{eq:intr-improved} and \eqref{eq:intr-ratios},
$|u_{x_i}-u_{x_i}(z)|\le\frac12t_i(\omega)\le t_i(\omega/4)$ a.e. in
$\mathcal E(\theta s/2,\omega/4)$.
\end{proof}

\subsection{H\"older continuity of the gradient}
We are now ready to prove our main theorem.

\begin{proof}[Proof of Theorem~\ref{thm:main}]
Let $B_{2R}=B_{2R}(x_0)\Subset\Omega$ and $M=\max\{1,\|\nabla u\|_{L^\infty(B_{2R})}\}$. 
We define
\[
 \alpha:=\frac{\log4}{p_n\log(2/\theta)-\log4}
 \qquad\text{and}\qquad
 \gamma:=1+(1+\alpha)\Big(1-\frac{p_1}{p_n}\Big).
\]
Then $\alpha$ depends only on $n$ and $p_n$. Since $\theta<1/4$ and $p_n\ge2$, we have $p_n\log(2/\theta)-\log4>(3p_n-2)\log2\ge2p_n\log2$, and hence
\begin{equation}\label{eq:alpha}
0<\alpha<\frac1{p_n}
\qquad\text{and}\qquad
\Big(\frac\theta2\Big)^{\alpha}=4^{-\frac{1+\alpha}{p_n}} .
\end{equation}
Moreover, since $\alpha p_n<1<p_1$ and $\gamma-1=1+p_1\big(\frac{\alpha}{p_1}-\frac{1+\alpha}{p_n}\big)$, we also have
\begin{equation}\label{eq:gamma}
\frac{\alpha}{p_1}-\frac{1+\alpha}{p_n}<0
\qquad\text{and}\qquad
1\le\gamma<2 .
\end{equation}
Let $z\in B_R$ be a Lebesgue point of $\nabla u$, so that $|\nabla u(z)|\le M$. 
For $k=0,1,2,\ldots$, we set
\[
 \omega_k:=4^{-k}(2M)^{p_n}.
\]

\textbf{Step 1 (iteration and decay on balls).} We first show that, for every $k\ge0$,
\begin{equation}\label{eq:iteration}
 \text{\eqref{eq:intr-assumed} holds with }s=(\theta/2)^k\,2MR\ \text{ and }\ \omega=\omega_k .
\end{equation}
Since $2M\ge1$ and $p_n\ge p_i$, we have $(2M)^{p_n/p_i}\ge2M\ge2|u_{x_i}(z)|$, and so $\omega_0=(2M)^{p_n}\ge|u_{x_i}(z)|^{p_i}$. 
Hence $t_i(\omega_0)=(2M)^{p_n/p_i}\ge2M$ for every $i$, with equality for $i=n$. 
Thus the longest semiaxis of $\mathcal E(2MR,\omega_0)$ equals $R$, and so $\mathcal E(2MR,\omega_0)\subset B_R(z)\subset B_{2R}$. 
Moreover, $|u_{x_i}-u_{x_i}(z)|\le2M\le t_i(\omega_0)$ a.e. in $B_{2R}$. 
Therefore, \eqref{eq:iteration} holds for $k=0$, and then for every $k\ge1$ by applying Lemma~\ref{lem:intrinsic} repeatedly.

We next replace the ellipsoids in \eqref{eq:iteration} by balls. By \eqref{eq:intr-width}, we have $t_i(\omega)^{p_i}\le \omega$ for every
$\omega>0$. Hence
\[
 t_i(\omega_k)\le \omega_k^{1/p_i}\le a_k:=\max\big\{\omega_k^{1/p_1},\omega_k^{1/p_n}\big\},\qquad i=1,\ldots,n,
\]
so that every semiaxis of the ellipsoid $\mathcal E\big((\theta/2)^k\,2MR,\omega_k\big)$ is at least
\[
 r_k:=\Big(\frac\theta2\Big)^{k}\,\frac{2MR}{a_k},
\]
and this ellipsoid contains the ball $B_{r_k}(z)$. Since we also have
$|u_{x_i}-u_{x_i}(z)|\le2M$ a.e. in $B_{2R}$, \eqref{eq:iteration} yields
\begin{equation}\label{eq:decay}
|u_{x_i}-u_{x_i}(z)|\le\min\{2M,a_k\}\qquad\text{a.e. in }\ B_{r_k}(z),
\quad i=1,\ldots,n,
\end{equation}
for every $k\ge0$. 
Note that $a_k=\omega_k^{1/p_1}$ if $\omega_k\ge1$, and $a_k=\omega_k^{1/p_n}$ if $\omega_k\le1$. 
In particular, $a_0=(2M)^{p_n/p_1}\ge2M$ and $r_0=(2M)^{1-p_n/p_1}R\le R$.
Moreover, since $\omega_{k+1}=\omega_k/4$, we have $4^{-1/p_1}a_k\le a_{k+1}\le4^{-1/p_n}a_k$, and hence
\begin{equation}\label{eq:radii}
\frac{4^{1/p_n}\theta}2\,r_k\le r_{k+1}\le\frac{4^{1/p_1}\theta}2\,r_k\le\theta\,r_k .
\end{equation}
In particular, $r_k\to0$ as $k\to\infty$.

\textbf{Step 2 (dependence on $M$).} We claim that
\begin{equation}\label{eq:M-claim}
 \min\{2M,a_k\}\le(2M)^{\gamma}\Big(\frac{r_k}R\Big)^{\alpha}
 \qquad\text{for every }k\ge0 .
\end{equation}
By \eqref{eq:alpha} and $4^{-k}=(2M)^{-p_n}\omega_k$, we have
\[
 \Big(\frac{r_k}R\Big)^{\alpha}
 =\Big(\frac\theta2\Big)^{k\alpha}\Big(\frac{2M}{a_k}\Big)^{\alpha}
 =4^{-\frac{k(1+\alpha)}{p_n}}\Big(\frac{2M}{a_k}\Big)^{\alpha}
 =\frac{\omega_k^{(1+\alpha)/p_n}}{2M\,a_k^{\alpha}} ,
\]
and so \eqref{eq:M-claim} is equivalent to
\begin{equation}\label{eq:M-claim2}
 \min\{2M,a_k\}\,a_k^{\alpha}\le(2M)^{\gamma-1}\omega_k^{\frac{1+\alpha}{p_n}} .
\end{equation}
Recall that $\gamma-1=(1+\alpha)(1-p_1/p_n)\ge0$. We distinguish three cases.

\emph{Case 1: $\omega_k\le1$.} Then $a_k=\omega_k^{1/p_n}$, and since $2M\ge1$,
\[
 \min\{2M,a_k\}\,a_k^{\alpha}\le a_k^{1+\alpha}=\omega_k^{\frac{1+\alpha}{p_n}}
 \le(2M)^{\gamma-1}\omega_k^{\frac{1+\alpha}{p_n}} .
\]

\emph{Case 2: $1<\omega_k\le(2M)^{p_1}$.} Then $a_k=\omega_k^{1/p_1}\le2M$, and hence
\[
 \min\{2M,a_k\}\,a_k^{\alpha}=\omega_k^{\frac{1+\alpha}{p_1}}
 =\omega_k^{(1+\alpha)(\frac1{p_1}-\frac1{p_n})}\omega_k^{\frac{1+\alpha}{p_n}}
 \le(2M)^{(1+\alpha)(1-\frac{p_1}{p_n})}\omega_k^{\frac{1+\alpha}{p_n}} .
\]

\emph{Case 3: $\omega_k>(2M)^{p_1}$.} Then $a_k=\omega_k^{1/p_1}>2M$, and by the first inequality in
\eqref{eq:gamma},
\[
 \min\{2M,a_k\}\,a_k^{\alpha}
 =2M\,\omega_k^{\frac{\alpha}{p_1}-\frac{1+\alpha}{p_n}}\omega_k^{\frac{1+\alpha}{p_n}}
 \le2M\,(2M)^{\alpha-(1+\alpha)\frac{p_1}{p_n}}\omega_k^{\frac{1+\alpha}{p_n}}
 =(2M)^{(1+\alpha)(1-\frac{p_1}{p_n})}\omega_k^{\frac{1+\alpha}{p_n}} .
\]
Thus \eqref{eq:M-claim2} holds in all cases, which proves \eqref{eq:M-claim}.

\textbf{Step 3 (H\"older estimate for the gradient).}
Let $z'\in B_R$ be another Lebesgue point of $\nabla u$. If
$|z-z'|\ge r_0$, then by \eqref{eq:M-claim} with $k=0$,
\[
 |u_{x_i}(z)-u_{x_i}(z')|\le2M=\min\{2M,a_0\}
 \le(2M)^{\gamma}\Big(\frac{r_0}R\Big)^{\alpha}
 \le(2M)^{\gamma}\left(\frac{|z-z'|}R\right)^{\alpha}
\]
for every $i$. If $0<|z-z'|<r_0$, we choose an integer $k\ge0$ such that
$r_{k+1}\le|z-z'|<r_k$. Since $z'\in B_{r_k}(z)$, averaging \eqref{eq:decay} over small balls
centered at $z'$ and letting their radii tend to zero, and then using \eqref{eq:M-claim},
\eqref{eq:radii} and \eqref{eq:alpha}, we obtain
\[
 \begin{split}
 |u_{x_i}(z')-u_{x_i}(z)|\le\min\{2M,a_k\}
 &\le(2M)^{\gamma}\Big(\frac{r_k}R\Big)^{\alpha}
 \le(2M)^{\gamma}\Big(\frac{2}{4^{1/p_n}\theta}\Big)^{\alpha}\Big(\frac{r_{k+1}}R\Big)^{\alpha}\\
 &=4^{1/p_n}(2M)^{\gamma}\Big(\frac{r_{k+1}}R\Big)^{\alpha}
 \le4^{1/p_n}(2M)^{\gamma}\left(\frac{|z-z'|}R\right)^{\alpha}
 \end{split}
\]
for every $i$. Since $4^{1/p_n}\le2$ and $2^{\gamma}<4$ by \eqref{eq:gamma}, we conclude that
\[
 |\nabla u(z)-\nabla u(z')|
 \le\sqrt n\,4^{1/p_n}(2M)^{\gamma}\left(\frac{|z-z'|}R\right)^{\alpha}
 \le8\sqrt n\,M^{\gamma}\left(\frac{|z-z'|}R\right)^{\alpha}
\]
in both cases. Therefore, \eqref{eq:main} holds for all Lebesgue points $x,y\in B_R$ of
$\nabla u$, with $c=8\sqrt n$. Since the Lebesgue points of $\nabla u$ are dense in $B_R$, it
follows that $\nabla u$ is H\"older continuous in $B_R$, after a modification on a set of
measure zero, and \eqref{eq:main} holds for all $x,y\in B_R$. 
Since $B_{2R}\Subset\Omega$ is arbitrary, we conclude that $u\in C^{1,\alpha}_{\loc}(\Omega)$.
\end{proof}

\section*{Acknowledgements}

M. Lee was supported by the National Research Foundation of Korea (NRF) grant funded by the Korea government (MSIT) (RS-2025-23525636). 
J. Ok was supported by the National Research Foundation of Korea (NRF) grant funded by the Korea government (MSIT) (RS-2025-24533680).  
J. Ok and B. Stroffolini were funded by the University of Naples Federico II through  the International Co-operation between University of Naples Federico II and Sogang University. 
The research of B. Stroffolini is part of the  FRA project 2024 UNINA  ``Variational analysis and modeling of Liquid Crystals''- E65F22000060001.

\subsection*{Data availability} No datasets were generated or analyzed during this study.

\subsection*{Conflict of interest} The authors declare no conflicts of interest.

\subsection*{AI statement} ChatGPT and Claude were used to improve the proofs, check intermediate calculations, and polish the language.

\end{document}